\documentclass[11pt,a4paper]{article}
\usepackage[margin=25mm]{geometry}
\usepackage{amsmath,amssymb,amsthm,mathtools,booktabs}
\usepackage{xcolor}
\usepackage[font=small,labelfont=bf,labelsep=period]{caption}
\usepackage{tikz}
\usetikzlibrary{arrows.meta}
\definecolor{nav}{RGB}{0,0,114}
\definecolor{cutink}{RGB}{23,79,100}
\ExplSyntaxOn
\cs_new:Npn \quiver_arrow_letter:n #1 { \mathsf{#1}\mkern0mu }
\cs_new:Npn \quiver_arrow_word:n #1
  { \tl_map_function:nN {#1} \quiver_arrow_letter:n }
\NewDocumentCommand{\arw}{m}{\exp_args:Ne \quiver_arrow_word:n {#1}}
\ExplSyntaxOff
\newcommand{\awalk}[1]{\langle\arw{#1}\rangle}
\newcommand{\vword}[1]{\langle\mathtt{#1}\rangle}
\newcommand{\edges}[1]{E_{#1}}
\tikzset{
  qvertex/.style={circle,draw=black,line width=.55pt,fill=white,
    minimum size=6mm,inner sep=.5pt,font=\small},
  qarrow/.style={-{Stealth[length=2.05mm,width=1.6mm]},draw=black,
    line width=.56pt,shorten <=.55pt,shorten >=.65pt},
  qcut/.style={qarrow,draw=cutink,line width=.78pt,dash pattern=on 3pt off 1.75pt},
  qadded/.style={qarrow,line width=1.15pt},
  qbridge/.style={preaction={draw=white,solid,arrows=-,line width=3pt}},
  qlabel/.style={font=\small,fill=white,inner sep=1pt}
}
\newcommand{\SquareQuiver}{%
  \begin{tikzpicture}
    \node[qvertex] (v1) at (-2.2, 1.15) {$1$};
    \node[qvertex] (v2) at ( 2.2, 1.15) {$2$};
    \node[qvertex] (v3) at ( 2.2,-1.15) {$3$};
    \node[qvertex] (v4) at (-2.2,-1.15) {$4$};
    \foreach \s/\t/\first/\second/\sty/\angle in
        {1/2/a/b/qarrow/11,2/3/c/d/qcut/25,3/4/e/f/qarrow/11,4/1/g/h/qarrow/25}{
      \draw[\sty] (v\s) to[bend left=\angle] node[qlabel,midway] {$\arw{\first}$} (v\t);
      \draw[\sty] (v\s) to[bend right=\angle] node[qlabel,midway] {$\arw{\second}$} (v\t);
    }
  \end{tikzpicture}%
}

\newcommand{\HirzebruchOneQuiver}{%
  \begin{tikzpicture}
    \node[qvertex] (v1) at (-2.2, 1.22) {$1$};
    \node[qvertex] (v2) at ( 2.2, 1.22) {$2$};
    \node[qvertex] (v3) at ( 2.2,-1.22) {$3$};
    \node[qvertex] (v4) at (-2.2,-1.22) {$4$};
    \draw[qarrow] (v1) -- node[qlabel,midway] {$\arw{a}$} (v2);
    \draw[qarrow] (v1) -- node[qlabel,pos=.29] {$\arw{b}$} (v3);
    \draw[qarrow,qbridge] (v4) -- node[qlabel,pos=.72] {$\arw{j}$} (v2);
    \draw[qarrow] (v2) to[bend left=24] node[qlabel,midway] {$\arw{c}$} (v3);
    \draw[qarrow] (v2) to[bend right=24] node[qlabel,midway] {$\arw{d}$} (v3);
    \draw[qcut] (v3) to[bend left=15] node[qlabel,midway] {$\arw{e}$} (v4);
    \draw[qcut] (v3) to node[qlabel,midway] {$\arw{f}$} (v4);
    \draw[qcut] (v3) to[bend right=15] node[qlabel,midway] {$\arw{g}$} (v4);
    \draw[qarrow] (v4) to[bend left=24] node[qlabel,midway] {$\arw{h}$} (v1);
    \draw[qarrow] (v4) to[bend right=24] node[qlabel,midway,right] {$\arw{i}$} (v1);
  \end{tikzpicture}%
}

\newcommand{\FiveVertexQuiver}[1]{%
  \begin{tikzpicture}
    \ifnum#1=0\relax
      \def\boundaryedge{qcut}%
    \else
      \def\boundaryedge{qarrow}%
    \fi
    \node[qvertex] (v1) at (-2.65, 0.47) {$1$};
    \node[qvertex] (v2) at ( 0,    1.70) {$2$};
    \node[qvertex] (v3) at ( 2.65, 0.47) {$3$};
    \node[qvertex] (v4) at ( 1.58,-1.36) {$4$};
    \node[qvertex] (v5) at (-1.58,-1.36) {$5$};

    \draw[\boundaryedge] (v5) .. controls (-4.55,-1.55) and (-4.15,3.28) ..
      node[qlabel,pos=.42,left] {$\arw{j}$} (v2);
    \draw[qarrow] (v2) .. controls (4.15,3.28) and (4.55,-1.55) ..
      node[qlabel,pos=.58,right] {$\arw{k}$} (v4);

    \draw[qarrow] (v1) to[bend left=12] node[qlabel,above] {$\arw{a}$} (v2);
    \draw[qarrow] (v1) to[bend right=12] node[qlabel,pos=.69,below] {$\arw{b}$} (v2);
    \draw[qarrow] (v2) to[bend left=12] node[qlabel,above] {$\arw{c}$} (v3);
    \draw[qarrow] (v2) to[bend right=12] node[qlabel,pos=.31,below] {$\arw{d}$} (v3);
    \draw[qarrow] (v3) -- node[qlabel,right] {$\arw{e}$} (v4);
    \draw[qarrow] (v4) -- node[qlabel,below] {$\arw{h}$} (v5);
    \draw[\boundaryedge] (v5) -- node[qlabel,left] {$\arw{i}$} (v1);

    \draw[qarrow] (v3) -- node[qlabel,pos=.27,below] {$\arw{f}$} (v5);
    \draw[\boundaryedge,qbridge]
      (v4) -- node[qlabel,pos=.73,below] {$\arw{g}$} (v1);

    \ifnum#1=1\relax
      \draw[qadded] (v1) to[bend left=8] node[qlabel,above] {$\arw{l}$} (v3);
      \draw[qadded] (v3) to[bend left=8] node[qlabel,below] {$\arw{m}$} (v1);
    \fi
    \pgfresetboundingbox
    \path[use as bounding box] (-4.15,-1.82) rectangle (4.15,2.25);
  \end{tikzpicture}%
}

\usepackage[colorlinks,linkcolor=nav,citecolor=nav,urlcolor=nav]{hyperref}
\hypersetup{pdftitle={Refined attractor Donaldson\textendash{}Thomas invariants of quiver models for local toric del Pezzo surfaces and local PdP2},pdfauthor={Yexu Xing}}
\newtheorem{theorem}{Theorem}[section]
\newtheorem{lemma}[theorem]{Lemma}
\newtheorem{proposition}[theorem]{Proposition}
\newtheorem{corollary}[theorem]{Corollary}
\newcommand{\C}{\mathbb C}\newcommand{\Z}{\mathbb Z}\newcommand{\PP}{\mathbb P}
\newcommand{\F}{\mathbb F}
\newcommand{\tr}{\operatorname{Tr}}\newcommand{\Exp}{\operatorname{Exp}}
\newcommand{\dvec}{\mathbf{d}}
\newcommand{\uvec}{\mathbf{u}}
\newcommand{\evec}{\mathbf{e}}
\newcommand{\pvec}{\mathbf{p}}
\newcommand{\hvec}{\mathbf{H}}
\newcommand{\kvec}{\mathbf{K}}
\newcommand{\diagvec}{\boldsymbol{\delta}}
\newcommand{\dimvec}{\operatorname{\underline{dim}}}
\newcommand{\supp}{\operatorname{supp}}
\newcommand{\dP}{\mathrm{dP}}
\newcommand{\PdP}{\mathrm{PdP}}
\title{Refined attractor Donaldson--Thomas invariants of quiver models\\ for local toric del Pezzo surfaces and local $\PdP_2$}
\author{Yexu Xing}\date{}
\begin{document}
\maketitle
\begin{abstract}
For each of the five smooth toric del Pezzo surfaces $S$, we compute the refined attractor Donaldson--Thomas invariants of a quiver with potential for $\operatorname{Tot}(K_S)$. In the unframed integer normalization the invariant is $1$ at each vertex simple, $-y^3-b_2(S)y-y^{-1}$ at every positive multiple of the all-ones vector, and zero in all other nonzero degrees. We recall the known local $\PP^2$ calculation and use the cut dimension bound to prove vanishing for local $\F_0$, $\F_1$, $\dP_2$ and $\dP_3$. The quivers for $\dP_2$ and for the weak del Pezzo surface $\PdP_2$ have the same skew Euler form. Comparing their stack series under the Cremonesi--S\'a deformation yields two additional families of primitive dimension vectors for $\PdP_2$, each with invariant $-y$. The two families correspond to the two possible starting vertices of an odd-length nilpotent Jordan chain in an oriented two-cycle.
\end{abstract}

\section{Refined attractor Donaldson--Thomas invariants}\label{sec:main}
For a quiver with potential associated to a local toric surface, which dimension vectors carry nonzero refined attractor DT invariants? We consider the five smooth toric del Pezzo surfaces $\PP^2$, $\F_0=\PP^1\times\PP^1$, $\F_1=\operatorname{Bl}_{p}\PP^2$, and the blow-ups $\dP_2,\dP_3$ of $\PP^2$ at two distinct points or three noncollinear points, respectively~\cite[Introduction]{KNP}. We also consider the weak del Pezzo surface $\PdP_2$ of~\cite[\S6.8]{MP}, whose toric blow-up from $\F_1$ produces a curve of self-intersection $-2$. In each case the local threefold is $X=\operatorname{Tot}(K_S)$. We fix the quivers with potential $(Q,W)$ of~\cite[\S\S6.3--6.6, 6.8]{MP} and, for $\dP_3$, Model~I of~\cite[\S5.3.1]{BMP}.

Write $Q_0$ for the vertices and $Q_1$ for the arrows. The ordinary Jacobian algebra is $J=\C Q/(\partial_\alpha W\mid\alpha\in Q_1)$, where $\partial_\alpha$ is the cyclic derivative. We consider all finite-dimensional $J$-modules over $\C$. For a module $M$ with vertex spaces $V_i$, write
\begin{equation*}
    \dimvec M=\dvec=(d_i)_{i\in Q_0},\qquad
    d_i=\dim_{\C}V_i,\qquad
    |\dvec|=\sum_{i\in Q_0}d_i.
\end{equation*}
Thus $|\dvec|$ is the total dimension and $\supp(\dvec)=\{i\in Q_0:d_i>0\}$ is the support. Write $\evec_i$ for the $i$th standard basis vector and $\diagvec=\sum_i\evec_i$ for the all-ones vector. Dimension vectors are ordered componentwise. The integer box $[0,\dvec]$ consists of the dimension vectors $\uvec$ with $0\le u_i\le d_i$ for all $i$.

For $\dvec\ne0$ the attractor weight $\theta=\theta_{\dvec}$ has components
\begin{equation}\label{eq:self}
 \theta_i=\theta_{\dvec}(\evec_i)=\sum_{\alpha:j\to i}d_j-\sum_{\alpha:i\to j}d_j .
\end{equation}
Write $\dvec^\perp=\{\tau\in(\mathbb R^{Q_0})^*:\tau(\dvec)=0\}$. A generic perturbation of $\theta_{\dvec}$ is a weight $\tau\in\dvec^\perp$ such that, for each $\uvec\in[0,\dvec]$, $\tau(\uvec)$ has the sign of $\theta_{\dvec}(\uvec)$ whenever the latter is nonzero, and $\tau(\uvec)\ne0$ whenever $\uvec\notin\mathbb Q\dvec$. We write $\tau_i=\tau(\evec_i)$.

A module $M$ with $\dimvec M=\dvec$ is $\tau$-semistable if $\tau(\dimvec U)\le0$ for every submodule $U$. It is $\tau$-stable if the inequality is strict for every nonzero proper submodule. We set $\Omega_*(\dvec;y)=\Omega_\tau(\dvec;y)$ in the unframed integer normalization of the refined Donaldson--Thomas (DT) invariants of Mozgovoy and Pioline~\cite[(3.12), Theorem~3.7 and \S3.6]{MP}. This definition uses the semistable theory for every dimension vector, including nonprimitive ones.

\begin{theorem}\label{thm:main}
Let $(Q,W)$ be the quiver with potential specified for $S=\PP^2,\F_0,\F_1,\dP_2$ or $\dP_3$ in Sections~\ref{sec:plane}--\ref{sec:hex}. Write $b_2(S)$ for the second Betti number. For every nonzero $\dvec\in\Z_{\ge0}^{Q_0}$ one has
\begin{equation*}
 \Omega_*(\dvec;y)=
 \begin{cases}
  1 & \dvec=\evec_i,\\
  -y^3-b_2(S)y-y^{-1} & \dvec=n\diagvec,\quad n\ge1,\\
  0 & \text{otherwise}.
 \end{cases}
\end{equation*}
\end{theorem}

\begin{theorem}\label{thm:pseudo}
For the five-vertex $\PdP_2$ quiver with potential~\eqref{eq:pseudoW}, put $\hvec=\evec_1+\evec_3$, $\kvec=\evec_2+\evec_4+\evec_5$ and $\diagvec=\hvec+\kvec$. For every nonzero $\dvec\in\Z_{\ge0}^{Q_0}$ one has
\begin{equation*}
 \Omega_*(\dvec;y)=
 \begin{cases}
 1 & \dvec=\evec_i,\\
 -y^3-3y-y^{-1} & \dvec=n\diagvec,\quad n\ge1,\\
 -y & \dvec=n\diagvec+\hvec\ \text{or}\ n\diagvec+\kvec,\quad n\ge0,\\
 0 & \text{otherwise}.
 \end{cases}
\end{equation*}
\end{theorem}

For local $\PP^2$, Bousseau, Descombes, Le Floch and Pioline proved Conjecture~6.2 of Mozgovoy and Pioline, including the diagonal invariant in every degree~\cite[(6.23)]{MP}~\cite[Theorem~1, (1.9)]{BDLP}. Section~\ref{sec:plane} gives their vanishing argument in cut notation. Mozgovoy and Pioline formulated the $\F_0$, $\F_1$ and $\dP_2$ predictions as Conjectures~6.3--6.5~\cite[(6.33), (6.42), (6.49)]{MP}. For $\F_0$, Le Floch, Pioline and Raj state the formula and credit Descombes with extending the local $\PP^2$ proof to this case~\cite[(1.4), footnote~6 and \S3.2]{LPR}. For these three surfaces and $\dP_3$, the expected-dimension calculations of Beaujard, Manschot and Pioline predict the vanishing in Theorem~\ref{thm:main}~\cite[(4.28)--(4.31), (4.45)--(4.49), (5.51)--(5.56), (5.66), (5.71)]{BMP}. For the double cuts of the four $\dP_3$ phases, see~\cite[Remark~6.6]{MP}.

The issue in applying an expected-dimension bound is to find a cut common to all stable modules of the given dimension vector~\cite[\S6]{BMP}. We consider nonconstant dimension vectors supported on at least two vertices. For some supports the stability inequality already gives a contradiction. In the remaining cases we perturb the attractor weight so that stability forces the arrows of one cut $I$ to vanish. Lemma~\ref{lem:bound} would then give $q_I(\dvec)\le1$, but the integral dimension vector gives $q_I(\dvec)>1$. For $\dP_2$ and $\dP_3$ the chosen cut maximizes the form among the boundary cuts. The same perturbation works for every possible stable factor of a semistable module, which is essential in nonprimitive degrees.

The weak surface $\PdP_2$ gives a different answer even though its quiver has the same skew Euler form as that of $\dP_2$. Theorem~\ref{thm:pseudo} proves Conjecture~6.8 of~\cite[(6.58)]{MP}. The two extra families distinguish it from the vanishing suggested in~\cite[Appendix~C.1, following (C.7)]{BMP}. Descombes gives a general toric formula up to a self-dual term and records the $\PdP_2$ prediction in another vertex numbering~\cite[Theorem~3.8, (5.16)]{Des}. We use the deformation of Cremonesi and S\'a~\cite[Appendix~A.1.2]{CS} to compute the change in the unframed stack series. Section~\ref{sec:pseudo} identifies the odd-length chains responsible for the two extra families. Corollary~\ref{cor:dt-difference} computes the difference of the integer invariants of the two models at every common stability weight generic for the chosen dimension vector.

\section{The cut dimension bound}\label{sec:bound}
In each quiver the vertices are numbered $1,\ldots,|Q_0|$ and the arrows have lower-case sans-serif names $\arw{a},\arw{b},\ldots$. An arrow and its linear map in a representation have the same name. Products act from right to left. For path enumeration we use angle brackets and write the arrows in traversal order. In Figure~\ref{fig:plane}, the product $\arw{da}$ and the word $\awalk{ad}$ both mean first $\arw{a}$, then $\arw{d}$. A vertex word such as $\vword{123}$ specifies the successive vertices and allows every choice of parallel arrows. We write $E_{ij}$ for the set of arrows from $i$ to $j$. A simple path visits each vertex at most once. For a simple cycle we allow the final return to the initial vertex.

A cut is a subset $I\subset Q_1$ such that each monomial of $W$ contains exactly one arrow in $I$, counted with multiplicity. Fix spaces $V_i$ of dimensions $d_i$. Write $U$ for the space of arrow tuples outside $I$ and $U_I$ for the space of tuples on $I$. For an arrow $\alpha$, let $s(\alpha)$ and $t(\alpha)$ denote its source and target. The cut relations define a map $R:U\to U_I^*$ by $R(x)=(\partial_\alpha W(x))_{\alpha\in I}$. The trace pairing gives $\tr W(x,B)=\langle B,R(x)\rangle$ for $x\in U$ and $B\in U_I$.

\begin{lemma}\label{lem:bound}
Fix a dimension vector $\dvec$ and a weight $\tau\in \dvec^\perp$. If every $\tau$-stable $J$-module of dimension vector $\dvec$ vanishes on $I$, then the existence of such a module requires
\begin{equation}\label{eq:bound}
 q_I(\dvec):=\sum_i d_i^2-\sum_{\alpha\in Q_1}d_{s(\alpha)}d_{t(\alpha)}
                    +2\sum_{\alpha\in I}d_{s(\alpha)}d_{t(\alpha)}\ \le\ 1 .
\end{equation}
\end{lemma}
\begin{proof}
The Jacobian equations are the critical equations $R(x)=0$ and $(dR_x)^*B=0$. At a stable point $(x,0)$ let $B'\in\ker(dR_x)^*$. Then $(x,B')$ again solves the equations. Every tuple of subspaces preserved by $(x,B')$ is also preserved by $(x,0)$, so $(x,B')$ is stable. By hypothesis $B'=0$. Hence $dR_x$ is surjective and the tangent space to $R^{-1}(0)$ at $x$ has dimension $\dim_{\C}U-\dim_{\C}U_I$. It contains the tangent to the change-of-basis orbit. Stability gives scalar stabilizer, so the orbit has dimension $\sum_i d_i^2-1$. Rearranging gives~\eqref{eq:bound}.
\end{proof}

\paragraph{The cut algebra and its Calabi--Yau completion.}
Quotienting $J$ by the ideal generated by the arrows in $I$ gives the cut algebra
\begin{equation*}
 A_I=\C(Q\setminus I)/(\partial_\alpha W\mid\alpha\in I).
\end{equation*}
Each $\partial_\alpha W$ is a relation from $t(\alpha)$ to $s(\alpha)$, and $W$ is cyclically equivalent to $\sum_{\alpha\in I}\alpha\,\partial_\alpha W$. For the boundary cuts used in Sections~\ref{sec:plane}--\ref{sec:hex}, opening the cyclic vertex order at the chosen boundary makes every remaining arrow point forward. Thus $Q\setminus I$ is acyclic. By Nakajima's criterion, $I$ is an internal perfect matching and $A_I$ is a finite-dimensional algebra of global dimension two~\cite[Proposition~3.5]{Nak}.

In the path algebra $\C(Q\setminus I)$, let $\mathcal R$ be the relation ideal and $\mathfrak m$ the arrow ideal. The cut derivatives generate $\mathcal R$~\cite[Observation~5.3]{Nak}. In each of the five potentials, every face has length at least three and every cyclically consecutive pair of arrows occurs only once. Any consecutive pair in a monomial of a cut derivative therefore determines its face and hence the unique cut arrow on that face. Each such monomial occurs in just one derivative and cannot properly contain another derivative monomial. Every path occurring in $\mathfrak m\mathcal R+\mathcal R\mathfrak m$ does contain one properly. Thus the classes of the cut derivatives are linearly independent and form a basis of $\mathcal R/(\mathfrak m\mathcal R+\mathcal R\mathfrak m)$.

In Keller's three-dimensional Calabi--Yau completion $\Pi_3(A_I)$ each minimal relation contributes a degree-zero arrow in the opposite direction~\cite[Theorem~6.10]{Keller}. These are precisely the arrows in $I$, and $H^0(\Pi_3(A_I))\cong J$.

For these cuts, $q_I(\dvec)$ is the Euler form of $A_I$ evaluated on $(\dvec,\dvec)$. Each deleted arrow removes an arrow term and contributes a relation term of the opposite sign. A stable module $M=(x,0)$ as in Lemma~\ref{lem:bound} factors through $A_I$. In the complex computing its self-extensions, $dR_x$ takes arrow variations to relation variations, and its cokernel is $\operatorname{Ext}^2_{A_I}(M,M)$. The surjectivity proved above gives
\begin{equation*}
 q_I(\dvec)=1-\dim_{\C}\operatorname{Ext}^1_{A_I}(M,M).
\end{equation*}

\paragraph{Extending paths by stability.}
Suppose all vertex weights are nonzero and all closed paths of positive length act by zero on a stable module supported on at least two vertices. At a negative vertex the incoming images span the vertex space, since otherwise there is a negative-weight simple quotient. At a positive vertex the outgoing maps have zero common kernel, since a line in the kernel gives a positive-weight submodule. A path acting nontrivially can therefore be extended backwards while its source has negative weight and forwards while its target has positive weight, preserving nonzero action at each step. A repeated vertex would give a closed subpath acting by zero. The extensions thus end in a simple path from a positive to a negative vertex.

\section{Local \texorpdfstring{$\PP^2$}{P2}}\label{sec:plane}
The total space of $\mathcal O_{\PP^2}(-3)$ resolves the scalar quotient $\C^3/\mu_3$, where $\zeta\in\mu_3$ acts by $(x,y,z)\mapsto(\zeta x,\zeta y,\zeta z)$. Its McKay quiver has three vertices, one for each character. Each coordinate gives an arrow from $i$ to $i+1$, with indices read modulo three. In Figure~\ref{fig:plane} the three coordinate directions at vertices $1$, $2$ and $3$ correspond, in order, to $(\arw{a},\arw{b},\arw{c})$, $(\arw{d},\arw{e},\arw{f})$ and $(\arw{g},\arw{h},\arw{i})$. The alternating cubic of~\cite[\S6.3]{MP} and~\cite[Figure~4]{BDLP} takes the form
\begin{equation}\label{eq:planeW}
 W=\arw{iea}+\arw{gfb}+\arw{hdc}-\arw{hfa}-\arw{idb}-\arw{gec}.
\end{equation}
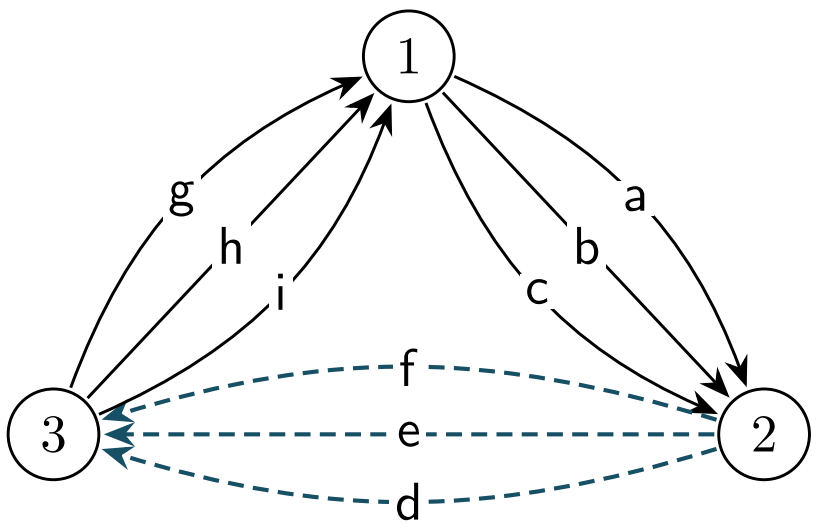
\begin{figure}[htbp]
\centering
\begin{tikzpicture}
  \node[qvertex] (v1) at (0,1.65) {$1$};
  \node[qvertex] (v2) at (2.35,-.85) {$2$};
  \node[qvertex] (v3) at (-2.35,-.85) {$3$};
  \foreach \s/\t/\first/\second/\third/\sty/\angle in
      {1/2/a/b/c/qarrow/23,2/3/d/e/f/qcut/17,3/1/g/h/i/qarrow/23}{
    \draw[\sty] (v\s) to[bend left=\angle] node[qlabel,midway] {$\arw{\first}$} (v\t);
    \draw[\sty] (v\s) to node[qlabel,midway] {$\arw{\second}$} (v\t);
    \draw[\sty] (v\s) to[bend right=\angle] node[qlabel,midway] {$\arw{\third}$} (v\t);
  }
\end{tikzpicture}
\caption{Local $\PP^2$. The dashed arrows $\arw{d},\arw{e},\arw{f}$ form the cut after cyclically labeling the vertices so that $d_1$ is minimal.}
\label{fig:plane}
\end{figure}

For the cut shown in Figure~\ref{fig:plane}, the remaining arrows run from $3$ through $1$ to $2$. Its Beilinson relations $\partial_\alpha W=0$ are given by
\begin{equation*}
 \partial_{\arw{d}}W=\arw{ch}-\arw{bi},\qquad
 \partial_{\arw{e}}W=\arw{ai}-\arw{cg},\qquad
 \partial_{\arw{f}}W=\arw{bg}-\arw{ah}.
\end{equation*}
All three relations run from $3$ to $2$. The completion adds one arrow from $2$ to $3$ for each relation, recovering the dashed triple $\arw{d},\arw{e},\arw{f}$.

\begin{proposition}\label{prop:plane}
Let $\dvec$ be a nonconstant dimension vector supported on at least two vertices. There is a generic perturbation $\tau$ of $\theta_{\dvec}$ such that no $\tau$-stable $J$-module has dimension vector $\dvec'\in[0,\dvec]\cap\mathbb Q_{>0}\dvec$.
\end{proposition}
\begin{proof}
We use the central-cycle argument of Bousseau, Descombes, Le Floch and Pioline~\cite[\S5.2]{BDLP}. Rotate the vertices so that $d_1=\min_i d_i$. Then $d_2,d_3>0$ and
\begin{equation*}
 \theta_{\dvec}=3(d_3-d_2,\,d_1-d_3,\,d_2-d_1).
\end{equation*}
For small $\epsilon>0$, the weight $\theta_{\dvec}+\epsilon(0,-1/d_2,1/d_3)$ belongs to $\dvec^\perp$ and has second component negative and third component positive. A further sufficiently small generic perturbation in $\dvec^\perp$ preserves these signs and all strict signs of $\theta_{\dvec}$ on the finite box $[0,\dvec]$.

Suppose that $M$ is a $\tau$-stable $J$-module with dimension vector $\dvec'$ as above. The three coordinates act on the sum of its vertex spaces by
\begin{equation*}
 T_x=\arw{a}+\arw{d}+\arw{g},\qquad T_y=\arw{b}+\arw{e}+\arw{h},\qquad T_z=\arw{c}+\arw{f}+\arw{i}.
\end{equation*}
The cyclic derivatives of~\eqref{eq:planeW} show that $T_x,T_y,T_z$ commute pairwise. Every cubic monomial in these operators also preserves each vertex space, so it is a module endomorphism. Stability makes it scalar. A nonzero scalar would make each factor of the monomial invertible. Such a factor maps each vertex space isomorphically onto the next, contrary to the nonconstancy of $\dvec'$. Hence every length-three path, as a vertex component of a cubic monomial, acts by zero.

The images of the incoming arrows at vertex $2$ span $V_2$. Otherwise a nonzero functional annihilating their sum would give a simple quotient of $M$ at $2$, whose negative weight contradicts stability. The outgoing arrows at $3$ have zero common kernel, since a line in the kernel gives a positive-weight submodule. For each arrow $p:2\to3$, every composite $s p r$ with $r:1\to2$ and $s:3\to1$ is zero. The spanning and kernel statements give $p=0$. Thus all stable $J$-modules of dimension vector $\dvec'$ vanish on the cut $I=\{\arw{d},\arw{e},\arw{f}\}$.

Lemma~\ref{lem:bound} now gives $q_I(\dvec')\le1$. Put $u=d'_2-d'_1$ and $v=d'_3-d'_1$. Then $u,v$ are nonnegative integers and $u+v\ge1$. By~\eqref{eq:bound},
\begin{equation}\label{eq:planecut}
\begin{aligned}
 q_I(\dvec')&=(d'_1)^2+(d'_2)^2+(d'_3)^2-3d'_1d'_2-3d'_1d'_3+3d'_2d'_3\\
        &=2d'_1(u+v)+u^2+v^2+3uv .
\end{aligned}
\end{equation}
If $d'_1>0$, the right-hand side is at least $3$. If $d'_1=0$, then $u=d'_2>0$ and $v=d'_3>0$, giving a lower bound of $5$. Both bounds contradict the necessary inequality.
\end{proof}

\section{Local \texorpdfstring{$\F_0$}{F0}}\label{sec:square}
\begin{figure}[htbp]
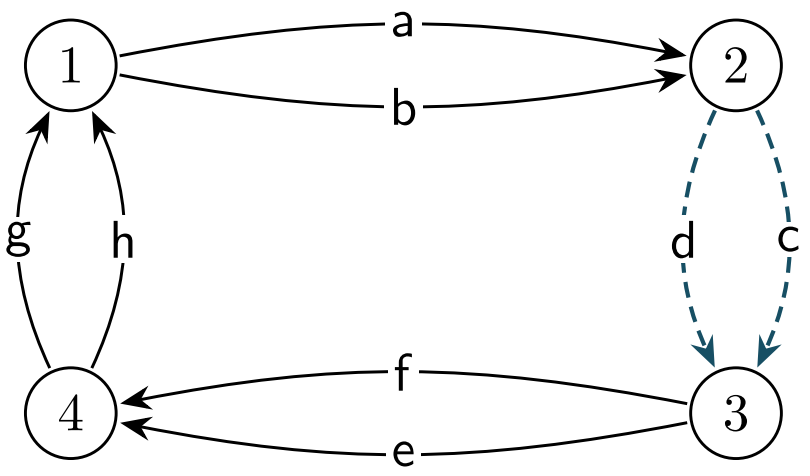

\centering
\SquareQuiver
\caption{Local $\F_0$. Each monomial of~\eqref{eq:squareW} runs once around the square. The dashed arrows $\arw{c},\arw{d}$ form the cut used in the full-support case.}
\label{fig:square}
\end{figure}

In the orbifold phase the quiver has two arrows from $i$ to $i+1$ at each of its four vertices, read cyclically (Figure~\ref{fig:square}). The four pairs in cyclic order are $(\arw{a},\arw{b})$, $(\arw{c},\arw{d})$, $(\arw{e},\arw{f})$ and $(\arw{g},\arw{h})$. With vertices $1,2,3,4$ corresponding to $0,1,2,3$ in~\cite[(6.25)]{MP}, the potential is
\begin{equation}\label{eq:squareW}
 W=\arw{hfca}+\arw{gedb}-\arw{gfda}-\arw{hecb}.
\end{equation}
The attractor weight has components $\theta_i=2(d_{i-1}-d_{i+1})$.

\begin{lemma}\label{lem:squarecycle}
On any stable $J$-module of nonconstant dimension vector, every path of length four acts by zero.
\end{lemma}
\begin{proof}
Label a choice within each ordered pair by its position, $1$ or $2$. The cyclic derivatives of~\eqref{eq:squareW} exchange the first and third labels of a length-three path while fixing its middle label. For example, the derivative with respect to $\arw{h}$ gives $\arw{fca}=\arw{ecb}$. Thus labels in any path can be permuted independently in the even and odd positions. Choose one arrow from each pair and write $w_i$ for the path starting at $i$ and running once around the chosen square. Then $\sum_i w_i$ is central. Indeed, for any arrow $\alpha:i\to i+1$ the paths $\alpha w_i$ and $w_{i+1}\alpha$ have the same multisets of even and odd labels. By stability this central element acts by a scalar. A nonzero scalar would give each chosen arrow a left and a right inverse up to scalar, by taking the two cyclic products at its endpoints. This would force all four dimensions to agree. Varying the choices proves the claim.
\end{proof}

Suppose $\dvec$ has full support and is nonconstant. After a cyclic rotation, $u=d_3-d_1$ and $v=d_2-d_4$ are both nonnegative, since rotation acts on $(u,v)$ by a quarter turn. The potential is preserved up to cyclic equivalence and sign. Now $\theta_{\dvec}=(-2v,-2u,2v,2u)$. Adding $\epsilon(-1/d_1,-1/d_2,1/d_3,1/d_4)$ for sufficiently small $\epsilon>0$ and making a further generic perturbation in $\dvec^\perp$ gives signs $(-,-,+,+)$. This also works when $\theta_{\dvec}=0$.

In this chamber both arrows $2\to3$ vanish on a stable $J$-module. Indeed, the incoming images at vertices $1$ and $2$ span their spaces, since a simple quotient there would have negative weight. Thus $V_2$ is spanned by the images of the length-two paths from $V_4$. The outgoing maps at $3$ have zero common kernel, since a line in that kernel would be a positive-weight submodule. Extending any path through $4\to1\to2\to3$ by either arrow out of $3$ gives zero by Lemma~\ref{lem:squarecycle}. The spanning and kernel conditions give $\arw{c}=\arw{d}=0$. These arrows form a cut $I$. Substitution in~\eqref{eq:bound} gives
\begin{equation*}
\begin{aligned}
 q_I(\dvec)&=\sum_{i=1}^4d_i^2-2(d_1d_2+d_3d_4+d_4d_1)+2d_2d_3\\
       &=2(d_1-d_4)^2+2d_1u+2d_4v+(u+v)^2 .
\end{aligned}
\end{equation*}
For $u+v>0$ this exceeds $1$ because $d_1,d_4\ge1$. For $u=v=0$ nonconstancy gives $d_1\ne d_4$, with the same conclusion. Lemma~\ref{lem:bound} excludes a stable $J$-module of dimension vector $\dvec$.

If the support is proper and contains a directed edge, take a terminal vertex $j$ in a nontrivial path component of the induced quiver. Every line at $j$ is a submodule with attractor weight $\theta_j=2d_{j-1}>0$, hence with $\tau_j>0$. If the support contains at least two vertices and no edge, all vertex spaces split as summands. Genericity and $\tau(\dvec)=0$ give a positive-weight summand. This excludes every proper support of size at least two.

Finally, for each nonzero integral $\dvec'=c\dvec\le\dvec$ on the same ray, the support and the signs of $\theta_{\dvec'}=c\theta_{\dvec}$ are unchanged. In full support the same rotation and perturbation force the same cut, and the integral estimate applies to $\dvec'$ itself. For proper support the same terminal vertex or positive summand rules out stability.

\section{Local \texorpdfstring{$\F_1$}{F1}}\label{sec:f1}
\begin{figure}[htbp]
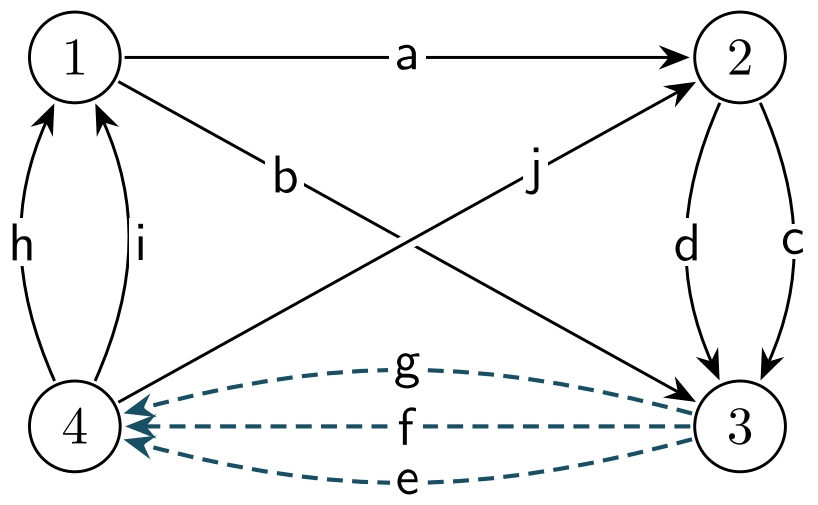

\centering
\HirzebruchOneQuiver
\caption{Local $\F_1$. The dashed arrows $\arw{e},\arw{f},\arw{g}$ from $3$ to $4$ form one of the cuts in Table~\ref{tab:cuts}. Each monomial of~\eqref{eq:f1W} contains exactly one of them.}
\label{fig:f1}
\end{figure}

Figure~\ref{fig:f1} shows the ten arrows. Within each parallel family the letters follow the superscript order in~\cite[(6.35)]{MP}, giving the potential
\begin{equation}\label{eq:f1W}
 W=\arw{hfda}+\arw{ieb}+\arw{jgc}-\arw{ifca}-\arw{hgb}-\arw{jed}.
\end{equation}

Put $s=2d_4-d_2-d_3$ and $t=d_1+d_4-2d_3$. The attractor weight~\eqref{eq:self} is
\begin{equation}\label{eq:plane}
 (\theta_1,\theta_2,\theta_3,\theta_4)=(s,t,t-2s,s-2t).
\end{equation}

\subsection{Closed paths and vertex dimensions}\label{sec:loops}
\begin{lemma}\label{lem:loops}
If a stable $J$-module for~\eqref{eq:f1W} has nonconstant dimension vector, every closed path of positive length acts by zero.
\end{lemma}
\begin{proof}
For each vertex idempotent $p_i$, the map $Z(J)\to p_iJp_i$ given by $z\mapsto p_i z$ is surjective. To check the dimer hypothesis for this fact, use the torus tiling of~\cite[\S6.5]{MP} with the $R$-charge $r$ defined by
\begin{equation*}
 r(\alpha)=
 \begin{cases}
  1/4 & \alpha=\arw{a},\\
  1/2 & \alpha\in\{\arw{c},\arw{d},\arw{h},\arw{i}\},\\
  3/4 & \alpha\in\{\arw{b},\arw{e},\arw{f},\arw{g},\arw{j}\}.
 \end{cases}
\end{equation*}
Each term in~\eqref{eq:f1W} has total charge $2$, and the sum of $1-r(\alpha)$ over the incident arrows at each vertex is $2$. This is a consistent positive $R$-charge. Bocklandt's equivalence theorem gives algebraic consistency~\cite[Theorem~10.1]{Bock}. In Broomhead's toric matrix algebra all diagonal corners are the same semigroup algebra, embedded diagonally as the center~\cite[\S5.2 and Lemma~5.6]{Broom}. This proves the asserted surjectivity for the ordinary Jacobian algebra. Schur's lemma now makes every closed path based at $i$ a scalar on $V_i$.

Suppose that a closed path acts nontrivially. Its scalar is nonzero and its trace is nonzero. If it visits all four vertices, all cyclic rotations have the same nonzero trace and hence act invertibly on their vertex spaces. Factoring the two rotations at the ends of each arrow shows that the arrow is both injective and surjective. Thus the four dimensions coincide.

A closed path missing a vertex must run around one of the triangles $\vword{1341}$ and $\vword{2342}$. The derivatives with respect to $\arw{e}$ and $\arw{g}$ give $\arw{bi}=\arw{dj}$ and $\arw{bh}=\arw{cj}$, respectively. Take the cube of the path. Inside one turn replace the segment $4\to1\to3$ by $4\to2\to3$ with the matching label, or make the reverse replacement for the other triangle. The cube allows an interior occurrence of the segment and leaves an occurrence of the original triangle. The resulting closed path visits all four vertices and acts by the same nonzero scalar as the cube. The preceding argument gives a contradiction.
\end{proof}

\subsection{The four cuts}\label{sec:cuts}
By Lemma~\ref{lem:loops} and the path extension argument in Section~\ref{sec:bound}, if a stable module has nonconstant dimension vector and every vertex weight is nonzero, each arrow acting nontrivially lies on a simple path from a positive to a negative vertex. The four lines $\theta_i=0$ in~\eqref{eq:plane} divide the $(s,t)$-plane into the eight open sectors of Table~\ref{tab:cuts}. The signs of $\tau$ select a row and hence a cut. For example, when vertices $1$ and $4$ have positive weight, the cut is $\edges{34}=\{\arw{e},\arw{f},\arw{g}\}$. On a sector wall we use the signs of the perturbation to select the row and the original weight to evaluate its last column.

\begin{table}[htbp]
\centering
\caption{Local $\F_1$. The positive vertices of $\tau$ determine a cut $I$. The correction $L_I(\dvec)$ in~\eqref{eq:corr} uses the unperturbed weight $\theta_{\dvec}$.}\label{tab:cuts}
\begin{tabular}{@{}lll@{}}
\toprule
Positive vertices of $\tau$ & Cut $I$ & $L_I(\dvec)$\\
\midrule
$\{1,2,3\},\ \{1,2\}$ & $\edges{41}\cup\edges{42}$ & $d_1\theta_1+d_2\theta_2-d_4\theta_4$\\
$\{1,2,4\},\ \{4\},\ \{1,4\}$ & $\edges{34}$ & $-d_3\theta_3+d_4\theta_4$\\
$\{3\},\ \{3,4\}$ & $\edges{13}\cup\edges{23}$ & $-d_1\theta_1-d_2\theta_2+d_3\theta_3$\\
$\{2,3\}$ & $\edges{12}\cup\edges{13}\cup\edges{42}$ & $-2d_1\theta_1+d_2\theta_2-d_4\theta_4$\\
\bottomrule
\end{tabular}
\end{table}

\begin{lemma}\label{lem:cuts}
In each sign pattern of Table~\ref{tab:cuts}, all maps on $I$ vanish on every stable $J$-module of nonconstant dimension vector. For positive set $\{1,4\}$ assume also $\tau_2+\tau_4>0$.
\end{lemma}
\begin{proof}
Each listed $I$ is a cut by~\eqref{eq:f1W}. We first rule out cut arrows by examining the endpoints of a simple path from a positive to a negative vertex.

For positive set $\{1,2,3\}$, every such path ends at $4$, so it cannot use an arrow leaving $4$. For $\{1,2\}$, a path leaving $4$ has already traversed $3\to4$ and must end at $3$ or $4$. This also forces a repetition. Both sectors therefore give the cut $\edges{41}\cup\edges{42}$.

For positive set $\{3\}$, a path starting at $3$ cannot return there. For $\{3,4\}$, a path entering $3$ either started at $3$, or started at $4$ and must return to $4$ to reach a negative vertex. This excludes $\edges{13}\cup\edges{23}$. For $\{1,2,4\}$ every path ends at $3$, and for $\{4\}$ it starts at $4$. In either case an arrow $3\to4$ would repeat a vertex. For $\{2,3\}$ the possible vertex words are $\vword{34}$, $\vword{341}$, $\vword{234}$ and $\vword{2341}$. They avoid $\edges{12}\cup\edges{13}\cup\edges{42}$.

For positive set $\{1,4\}$, the path $\vword{1342}$ is the only simple path from a positive to a negative vertex that traverses an arrow $3\to4$, up to the choice of parallel arrow. Fix $p\in\{\arw{e},\arw{f},\arw{g}\}$. Then $\arw{h}p=\arw{i}p=0$, since neither composite extends to such a path. Also $\arw{cj}p=\arw{dj}p=0$ by Lemma~\ref{lem:loops}. If $0\ne v\in\operatorname{im}p$, the line $\C v$ at $4$ together with $\C\,\arw{j}v$ at $2$ therefore forms a submodule. Its weight is either $\tau_4$ or $\tau_2+\tau_4$, both positive. Hence $p=0$.
\end{proof}

For instance, $\dvec=(1,1,2,2)$ gives $\theta=(1,-1,-3,3)$. The two possible submodules in the last paragraph have $\theta_{\dvec}$-weights $3$ and $2$. Both inequalities persist under a sufficiently small perturbation, even though the path $\vword{1342}$ uses all four vertices exactly once.

\subsection{The dimension inequality and its walls}\label{sec:arith}
\begin{proposition}\label{prop:f1}
Let $\dvec$ be a nonconstant dimension vector supported on at least two vertices. There is a generic perturbation $\tau$ of $\theta_{\dvec}$ such that no $\tau$-stable $J$-module has dimension vector $\dvec'\in[0,\dvec]\cap\mathbb Q_{>0}\dvec$.
\end{proposition}
\begin{proof}
If the quiver induced on the support is acyclic, it has a sink $j$. Every pair of distinct vertices in this quiver is joined by an arrow in one direction, so the sink has a predecessor in the support. We have $\theta_j>0$ and every line at $j$ is a submodule. We may therefore assume that the support contains a cycle. It then contains $3,4$ and at least one of $1,2$.

First suppose $(s,t)\ne(0,0)$. Choose an open sector in~\eqref{eq:plane} whose closure contains $(s,t)$, and choose a nearby weight with that sector's signs. If a coordinate of $\theta_{\dvec}$ vanishes, it is the only one, because any two of the four linear forms in~\eqref{eq:plane} are independent. Some vertex in the support has nonzero weight. Adjust its coordinate by a quantity tending to zero with the perturbation so that $\tau(\dvec)=0$. This preserves the chosen signs. In the sector with positive set $\{1,4\}$ we can also keep $\tau_2+\tau_4>0$, since $\theta_2+\theta_4=s-t>0$ on its closure away from the origin. We may now avoid the finitely many proper hyperplanes of $\dvec^\perp$ specified in Section~\ref{sec:main}, keeping all strict signs of $\theta_{\dvec}$ on the finite box $[0,\dvec]$.

For any cut $I$ in Table~\ref{tab:cuts}, expansion of~\eqref{eq:bound} using~\eqref{eq:plane} gives the identities of~\cite[(4.45)--(4.49)]{BMP},
\begin{align}
 q_I(\dvec)&=q_{\mathrm{ref}}(\dvec)+\tfrac23 L_I(\dvec),\label{eq:corr}\\
 q_{\mathrm{ref}}(\dvec)&=\tfrac12\big[(d_1-d_2)^2+(d_3-d_4)^2\big]
       +\tfrac13\big[(d_2-d_3)^2+(d_1-d_4)^2\big]\notag\\
     &\quad+\tfrac16\big[(d_2-d_4)^2+(d_1-d_3)^2\big].\label{eq:q}
\end{align}
For example, deleting $\edges{34}$ changes the contribution $-3d_3d_4$ of that arrow family to $+3d_3d_4$, giving~\eqref{eq:corr} with $L_I(\dvec)=-d_3\theta_3+d_4\theta_4$.
Each summand of $L_I$ is nonnegative in the closed sector in question. In the three-term rows at least two coefficients belong to vertices in the support. In the two-term row both $d_3$ and $d_4$ are positive. The two corresponding weight forms cannot both vanish away from $(0,0)$, hence $L_I(\dvec)>0$. This applies on the triangular supports as well as on full support.

For any nonconstant integer vector we have
\begin{equation}\label{eq:range}
 q_{\mathrm{ref}}(\dvec)\ \ge\ \max_i d_i-\min_i d_i\ \ge\ 1 .
\end{equation}
Indeed, replace each squared difference in~\eqref{eq:q} by its absolute value, a lower bound for an integral difference squared. Regard each coefficient as an undirected edge weight. For every integer $k$ between $\min_i d_i+1$ and $\max_i d_i$, the edges crossing $\{i:d_i\ge k\}$ contribute their weights once. The total edge weight crossing a singleton is $1$. For the three partitions into two pairs the crossing weights are $1$, $4/3$ and $5/3$. Summing over $k$ gives~\eqref{eq:range}. Equations~\eqref{eq:corr} and~\eqref{eq:range} imply $q_I(\dvec)>1$. Lemmas~\ref{lem:cuts} and~\ref{lem:bound} exclude a stable module.

If $(s,t)=(0,0)$, the integral solutions are
\begin{equation*}
             \dvec=(d_4+2k,d_4-k,d_4+k,d_4),\qquad k\in\Z.
\end{equation*}
Nonconstancy gives $k\ne0$, so the range is $3|k|$. Since $d_4>0$ and at least one of the first three vertices belongs to the support, we can choose a weight in $\dvec^\perp$ positive at $1,2,3$ and negative at $4$, then make it generic there. Lemma~\ref{lem:cuts} gives the cut $\edges{41}\cup\edges{42}$. We have $L_I(\dvec)=0$ and $q_I(\dvec)=q_{\mathrm{ref}}(\dvec)\ge3$, again a contradiction.

For an integral $\dvec'\in\mathbb Q_{>0}\dvec$ with $\dvec'\le \dvec$, the support, the chosen sector and the signs of the unperturbed weights are the same. The same $\tau$ lies in $(\dvec')^\perp$. The estimates above apply to the integer vector $\dvec'$ itself, so the conclusion also holds for proper proportional factors.
\end{proof}

\section{Local \texorpdfstring{$\dP_2$}{dP2}}\label{sec:dp}
\begin{figure}[htbp]
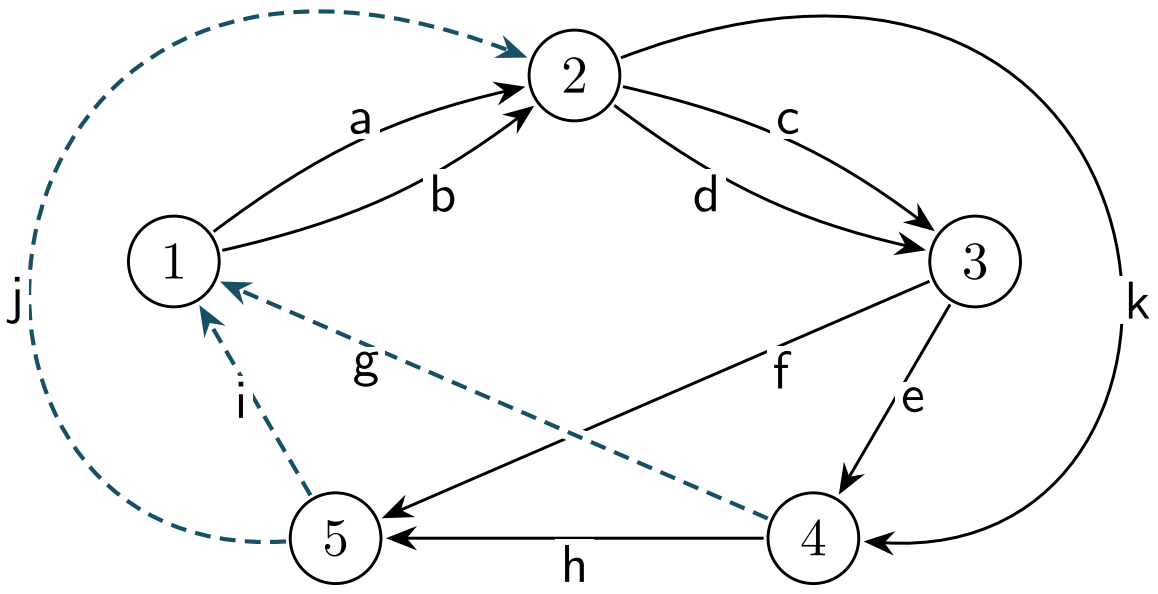

\centering
\FiveVertexQuiver{0}
\caption{Local $\dP_2$, phase~II. The dashed arrows $\arw{g},\arw{i},\arw{j}$ form the cut $I_5$ across the boundary between $5$ and $1$. Moving the boundary around the cyclic vertex order gives the other cuts in~\eqref{eq:dpcuts}.}
\label{fig:dp}
\end{figure}

We use phase~II of~\cite[\S6.6]{MP}, also called Model~II in~\cite[\S5.2.2]{BMP}. The parallel arrows $\arw{a},\arw{b}:1\to2$ and $\arw{c},\arw{d}:2\to3$ are indexed in the order of their superscripts in~\cite[(6.44)]{MP}. With the labels of Figure~\ref{fig:dp}, the potential is
\begin{equation}\label{eq:dpW}
 W=\arw{ifcb}+\arw{geda}+\arw{jhk}-\arw{gkb}-\arw{jfd}-\arw{iheca}.
\end{equation}
For example, the product $\arw{ifcb}$ traverses the arrow sequence $\awalk{bcfi}$ and the vertex sequence $\vword{12351}$.

\subsection{Cycles in the five-vertex quiver}\label{sec:dpcycles}
\begin{lemma}\label{lem:dpcycles}
For a stable module of nonconstant dimension vector over the Jacobian algebra of~\eqref{eq:dpW}, every positive-length closed path acts by zero.
\end{lemma}
\begin{proof}
The torus tiling in~\cite[\S6.6]{MP} has a consistent $R$-charge. In the arrow order $\arw{a},\ldots,\arw{k}$, take the charges to be
\begin{equation*}
           \tfrac14(2,3,2,3,1,2,2,2,1,3,3).
\end{equation*}
Writing $r(\alpha)$ for the charge of an arrow, one finds $\sum_{\alpha\in F}r(\alpha)=2$ on each face $F$ and $\sum_{\alpha\text{ incident at }v}(1-r(\alpha))=2$ at each vertex $v$. As in Lemma~\ref{lem:loops}, algebraic consistency and the description of the diagonal corners imply that every closed path acts by a scalar on the space at its base vertex~\cite[Theorem~10.1]{Bock}~\cite[\S5.2 and Lemma~5.6]{Broom}.

Table~\ref{tab:cycles} lists the simple cycles, up to rotation. To enumerate them, start at the least vertex of each cycle and extend to unused vertices until the path closes. From vertex $1$ the possible vertex words are $\vword{12341}$, $\vword{123451}$, $\vword{12351}$, $\vword{1241}$ and $\vword{12451}$. The cycles avoiding $1$ have words $\vword{23452}$, $\vword{2352}$ and $\vword{2452}$. The parallel arrows give the letter choices displayed. In each row a cyclic derivative identifies a segment of one word with a segment of the next, up to rotation. The second column specifies these derivatives in order. For example, $\partial_{\arw{d}}W$ identifies the walk $\awalk{ega}$ with $\awalk{fj}$, joining $\awalk{aceg}$ to $\awalk{cfj}$.

\begin{table}[htbp]
\centering
\caption{Local $\dP_2$, phase~II. Simple cycles and the Jacobian relations connecting them. The cycles in each row together visit all five vertices.}\label{tab:cycles}
\begin{tabular}{@{}ll@{}}
\toprule
Cycles in traversal order & Differentiation arrows\\ \midrule
$\awalk{aceg},\ \awalk{cfj}$                         & $\arw{d}$\\
$\awalk{acehi},\ \awalk{bcfi},\ \awalk{bkg},\ \awalk{hjk},\ \awalk{dfj},\ \awalk{adeg}$ & $\arw{c},\arw{b},\arw{k},\arw{j},\arw{d}$\\
$\awalk{acfi},\ \awalk{akg}$                         & $\arw{b}$\\
$\awalk{adehi},\ \awalk{bkhi},\ \awalk{bdfi}$                & $\arw{g},\arw{j}$\\
$\awalk{adfi},\ \awalk{akhi}$                        & $\arw{j}$\\
$\awalk{bceg},\ \awalk{cehj}$                        & $\arw{k}$\\
$\awalk{bcehi},\ \awalk{bdeg},\ \awalk{dehj}$                & $\arw{a},\arw{k}$\\
$\awalk{bdehi}$                              & ---\\
\bottomrule
\end{tabular}
\end{table}

If any closed path acts nontrivially, it contains a simple cycle with nonzero action, since a zero subpath kills the entire product. That cycle acts by a nonzero scalar and has nonzero trace. Trace is invariant under rotation and the replacements in its row of Table~\ref{tab:cycles}. Hence every rotation of every cycle in the row acts by a nonzero scalar. At the source and target of any arrow on such a cycle the two cyclic products are invertible, so the arrow is an isomorphism. Any two cycles in the row meet, since each visits at least three of the five vertices. The union contains all five vertices, which would force their dimensions to coincide.
\end{proof}

\subsection{The cut in each stability sector}\label{sec:dpsectors}
Place the vertices in cyclic order $1,\ldots,5$. Every arrow goes forward one or two places. Let $I_\ell$ consist of all arrows that cross the boundary just after vertex $\ell$, including arrows that skip a vertex. Explicitly,
\begin{equation}\label{eq:dpcuts}
\begin{aligned}
 I_1&=\edges{12}\cup\edges{52},&
 I_2&=\edges{23}\cup\edges{24},\\
 I_3&=\edges{24}\cup\edges{34}\cup\edges{35},&
 I_4&=\edges{35}\cup\edges{41}\cup\edges{45},\\
 I_5&=\edges{41}\cup\edges{51}\cup\edges{52}.
\end{aligned}
\end{equation}
Every term of $W$ travels once round the circle and contains exactly one arrow in each $I_\ell$. With $s=\theta_1$ and $t=\theta_4$,~\eqref{eq:self} gives
\begin{equation}\label{eq:dpplane}
 \theta=(s,-s-2t,-s,t,s+t),\qquad
 s=d_4+d_5-2d_2,\quad t=-d_1+d_2+d_3-d_5 .
\end{equation}
The four lines where a component vanishes divide the plane into eight sectors. In each, the positive vertices form a cyclic interval $P$. We take $I_\ell$ at the boundary immediately before $P$. We will show first that every stable module in the chosen chamber vanishes on this cut, and then that the same boundary maximizes $q_{I_\ell}(\dvec)$.

\begin{table}[htbp]
\centering
\caption{Local $\dP_2$, phase~II. The third column lists the simple paths from $P$ to its complement crossing $I_\ell$, up to parallel arrows. The last column retains those for which the substitution from $\partial_{\arw{h}}W=0$ does not force a repeated vertex.}\label{tab:dpsectors}
\begin{tabular}{@{}clll@{}}
\toprule
$P$ & $\ell$ & Simple paths crossing $I_\ell$ & Paths remaining\\
\midrule
$\{1,2\}$         &5& --- & ---\\
$\{1,2,5\}$       &4& --- & ---\\
$\{1,5\}$         &4& --- & ---\\
$\{1,4,5\}$       &3& --- & ---\\
$\{3,4,5\}$       &2& $\vword{35241},\ \vword{52341},\ \vword{5241}$ & $\vword{52341}$\\
$\{3,4\}$         &2& $\vword{35241},\ \vword{41235}$ & $\vword{41235}$\\
$\{2,3,4\}$       &1& $\vword{35241},\ \vword{41235}$ & $\vword{41235}$\\
$\{2,3\}$         &1& $\vword{35124},\ \vword{3524},\ \vword{35241}$ & $\vword{35124}$\\
\bottomrule
\end{tabular}
\end{table}

\begin{lemma}\label{lem:dpzero}
Let $\dvec$ be nonconstant and supported on at least two vertices. One can choose a generic perturbation $\tau\in \dvec^\perp$ and a cut $I_\ell$ from Table~\ref{tab:dpsectors} so that every $\tau$-stable module of dimension vector $\dvec$ vanishes on $I_\ell$. For this choice the unperturbed weights are nonnegative on $P$ and nonpositive on its complement.
\end{lemma}
\begin{proof}
We first describe the path argument when the vertex signs of $\tau$ have the positive set $P$ of a row of the table. By Lemma~\ref{lem:dpcycles} and the path extension argument of Section~\ref{sec:bound}, if an arrow in the cut acts nontrivially, it extends to a simple path from $P$ to its complement whose action is nonzero. The third column lists every possible vertex word. It can be checked by starting at each vertex of $P$, adjoining each outgoing neighbor not already visited, and retaining every prefix ending outside $P$ that crosses the cut. For example, for $P=\{3,4\}$ the only way to cross using $\arw{k}:2\to4$ is $\vword{35241}$ and the only way using an arrow in $\edges{23}$ is $\vword{41235}$.

Differentiating with respect to $\arw{h}:4\to5$ gives $\arw{kj}=\arw{ecai}$. Thus a segment $\vword{524}$ may be replaced by $\vword{51234}$, with $\arw{a}$ and $\arw{c}$ on the two pairs of parallel arrows. Any path containing $\vword{3524}$ or $\vword{5241}$ then visits $3$ or $1$ twice and vanishes. The three remaining possibilities yield the following submodules if the full path is nonzero. Choose a vector on which its composite is nonzero.
\begin{itemize}
\item On $\vword{52341}$, take the image of this vector after $\vword{523}$. Its span at $3$ generates lines at $4$ and $1$. Every other continuation through the arrows leaving these three vertices repeats a vertex of the path already traversed. For example, the alternative arrow $\arw{f}:3\to5$ returns to the initial vertex $5$. The submodule has dimension vector $\evec_1+\evec_3+\evec_4$ and $\theta_{\dvec}$-weight $t$.
\item On $\vword{41235}$, take the image after $\vword{4123}$. The arrow $\arw{e}:3\to4$ returns to $4$, while $\arw{f}:3\to5$ is nonzero on the chosen line. Both arrows from $5$, namely $\arw{i}$ and $\arw{j}$, return to a visited vertex. This gives a submodule of dimension vector $\evec_3+\evec_5$, again of $\theta_{\dvec}$-weight $t$.
\item On $\vword{35124}$, take the image after $\vword{3512}$. Both arrows in $\edges{23}$ return to $3$, and after $\arw{k}:2\to4$ both arrows out of $4$ return to visited vertices. The submodule has dimension vector $\evec_2+\evec_4$ and $\theta_{\dvec}$-weight $-s-t$.
\end{itemize}
The surviving arrows along each of these submodules are single arrows. Thus the indicated lines are preserved by every arrow, even when the original spaces have arbitrarily large dimension.

We now choose $\tau$ so that the relevant submodule weights stay positive. If $\theta\ne0$, take an incident open sector at $(s,t)$. For $s=0$ take the side $s>0$, whose four rows have no surviving path. For $s<0$ and $t=0$ take the side $t<0$. With these choices, the rows with $\vword{52341}$ or $\vword{41235}$ have $t>0$ already at the unperturbed point. The row with $\vword{35124}$ has $s<0$, $t\le0$ and $-s-t>0$. No supplementary inequality is required for $s>0$.

To realize these signs, first take a nearby point in the chosen sector of~\eqref{eq:dpplane}. If some vertex in the support has nonzero attractor weight, adjust its coordinate by a quantity tending to zero with the displacement to restore $\tau(\dvec)=0$. All the required strict inequalities survive. The only case with $\theta\ne0$ and support of size at least two on which all weights vanish is support $\{1,3\}$ with $s=0$, since only the first and third forms in~\eqref{eq:dpplane} are proportional. This support has no arrows. Any generic perturbation gives a positive-weight summand, so there is no stable module. In this case we can also realize the chosen signs by taking $\tau_1>0$ and $\tau_3=-d_1\tau_1/d_3<0$ sufficiently small.

If $\theta=0$, use $P=\{1,2\}$. Every nonzero nonnegative solution of $d_4+d_5=2d_2$ and $d_2+d_3=d_1+d_5$ has positive total dimension both in $P$ and in its complement. Thus this orthant meets $\dvec^\perp$, and its row has no surviving path. In all cases a further small perturbation in $\dvec^\perp$ avoids the finitely many hyperplanes specified in Section~\ref{sec:main} and preserves the sign of every nonzero $\theta_{\dvec}(\uvec)$ for $\uvec\in[0,\dvec]$. Any of the submodules above would then have positive $\tau$-weight. This proves the assertion.
\end{proof}

\subsection{A lower bound for the five cut forms}\label{sec:dpform}
For $I_\ell$ as in~\eqref{eq:dpcuts} let $m_\ell=\sum_{\alpha\in I_\ell}d_{s(\alpha)}d_{t(\alpha)}$. The cuts in~\cite[(5.51)--(5.55)]{BMP} give the five forms $q_{I_\ell}$ of~\eqref{eq:bound}. To compare the selected form with their average, note that moving a boundary past vertex $\ell$ adds its outgoing arrows and removes its incoming arrows. Hence
\begin{equation*}
                 m_\ell-m_{\ell-1}=-d_\ell\theta_\ell
                 \qquad(\ell\bmod 5).
\end{equation*}
Around the positive interval $P$ the sequence is nonincreasing, and around its complement it is nondecreasing. The boundary immediately before $P$ maximizes $m_\ell$ and therefore $q_{I_\ell}$. This remains true when some unperturbed weights vanish or some vertices lie outside the support.

\begin{proposition}\label{prop:dp}
For every nonconstant $\dvec$ of support size at least two, the cut selected in Lemma~\ref{lem:dpzero} satisfies $q_{I_\ell}(\dvec)>1$. For this $\tau$ there is no $\tau$-stable module with dimension vector $\dvec'\in[0,\dvec]\cap\mathbb Q_{>0}\dvec$.
\end{proposition}
\begin{proof}
Average the five cut forms with positive coefficients $(3,3,1,2,1)/10$ in the order $\ell=1,\ldots,5$. By~\eqref{eq:bound} the result is the weighted graph form
\begin{equation}\label{eq:average}
 \overline q(\dvec)=\tfrac12\sum_{i<j} w_{ij}(d_i-d_j)^2,\qquad
 \begin{array}{c|rrrrrrrrrr}
 ij&12&13&14&15&23&24&25&34&35&45\\ \hline
 5w_{ij}&4&0&2&4&4&1&1&4&2&3 .
 \end{array}
\end{equation}
For example, the two arrows in $\edges{12}$ occur only in $I_1$. Their averaged contribution to the coefficient of $d_1d_2$ is $-2+4(3/10)=-4/5$. Each vertex has weighted degree $2$, which gives coefficient $1$ on each $d_i^2$.

Integrality gives $(d_i-d_j)^2\ge |d_i-d_j|$. In the sum of the absolute differences, the contribution of a level $\{i:d_i\ge k\}$ is the sum of the weights of the edges crossing that set. A singleton or its complement has crossing weight $2$. A two-element set $\{i,j\}$ or its complement has crossing weight $4-2w_{ij}>2$, since every $w_{ij}<1$. There are $\max_i d_i-\min_i d_i$ nontrivial integer levels, so the maximum property and~\eqref{eq:average} give
\begin{equation*}
             q_{I_\ell}(\dvec)\ \ge\ \overline q(\dvec)
                       \ \ge\ \max_i d_i-\min_i d_i\ \ge\ 1 .
\end{equation*}
If $q_{I_\ell}(\dvec)\le1$, equality holds throughout. There is exactly one nontrivial level and it is a singleton or its complement. Hence $\dvec=n\diagvec+\evec_i$ or $n\diagvec-\evec_i$ for some $i$ and integer $n$. Equality to the average implies that all five cut forms attain the maximum, since all five coefficients are positive. Thus $d_j\theta_j=0$ for every $j$.

Each vertex has the same number of incoming and outgoing arrows, so $\theta_{\diagvec}=0$. For either candidate $\theta_{\dvec}=\pm\theta_{\evec_i}$, which is nonzero at every neighbor of $i$ because all arrows between a pair of vertices have the same direction. Since the support has size at least two, $n\ge1$, and each neighbor belongs to the support. This contradicts $d_j\theta_j=0$. We have proved $q_{I_\ell}(\dvec)>1$, so Lemmas~\ref{lem:dpzero} and~\ref{lem:bound} exclude a stable module.

For $\dvec'$ as in the statement, the same $\tau$ has the same vertex signs and strictly positive weights for the obstructing submodules. If $\dvec'=c\dvec$, its attractor weight is $\theta_{\dvec'}=c\theta_{\dvec}$. Thus the same cut is forced and is maximal. Applying the integral estimate to $\dvec'$ excludes a stable module with that dimension vector.
\end{proof}

\section{Local \texorpdfstring{$\dP_3$}{dP3}}\label{sec:hex}
\begin{figure}[htbp]
\centering
\begin{tikzpicture}
  \node[qvertex] (v1) at (-2.55,  .97) {$1$};
  \node[qvertex] (v2) at ( 0,    1.95) {$2$};
  \node[qvertex] (v3) at ( 2.55,  .97) {$3$};
  \node[qvertex] (v4) at ( 2.55, -.97) {$4$};
  \node[qvertex] (v5) at ( 0,   -1.95) {$5$};
  \node[qvertex] (v6) at (-2.55, -.97) {$6$};

  \foreach \s/\t/\name/\sty in
    {1/2/a/qarrow,2/3/b/qarrow,3/4/c/qarrow,4/5/d/qarrow,5/6/e/qarrow,6/1/f/qcut}{
    \draw[\sty] (v\s) -- node[qlabel,midway] {$\arw{\name}$} (v\t);
  }
  \draw[qarrow] (v1) -- node[qlabel,midway] {$\arw{g}$} (v3);
  \draw[qarrow] (v3) -- node[qlabel,pos=.47,below left] {$\arw{i}$} (v5);
  \draw[qcut] (v5) -- node[qlabel,pos=.47] {$\arw{k}$} (v1);
  \draw[qarrow,qbridge] (v2) -- node[qlabel,pos=.48] {$\arw{h}$} (v4);
  \draw[qarrow,qbridge] (v4) -- node[qlabel,midway] {$\arw{j}$} (v6);
  \draw[qcut,qbridge] (v6) -- node[qlabel,pos=.52,above left] {$\arw{l}$} (v2);
\end{tikzpicture}
\caption{Local $\dP_3$, Model~I. The dashed arrows $\arw{f},\arw{k},\arw{l}$ cross the boundary between vertices $6$ and $1$ in the cyclic order. Each monomial of $W$ contains exactly one of them.}
\label{fig:hex}
\end{figure}
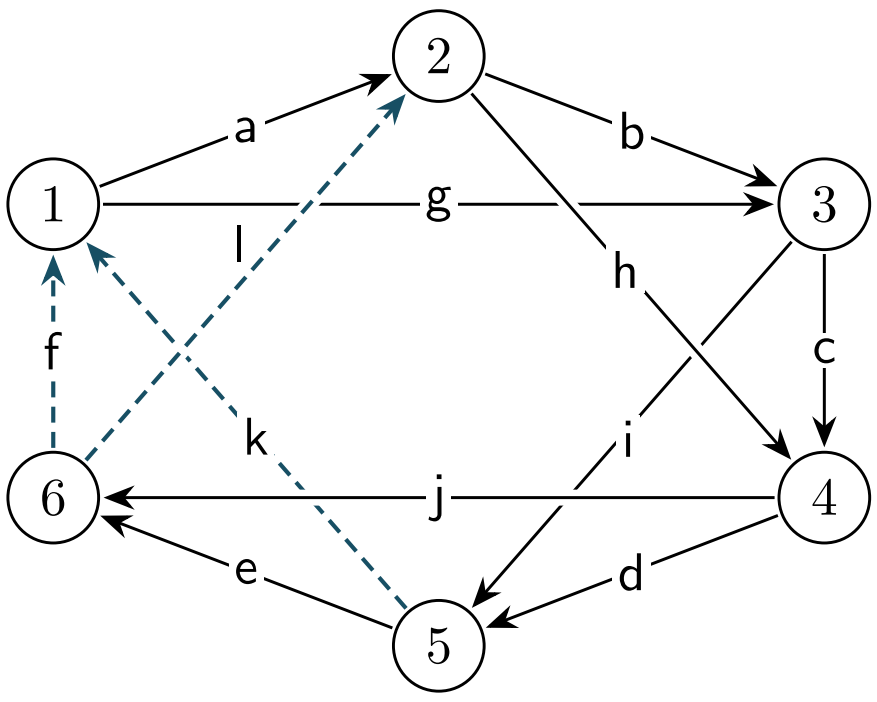

In Model~I the vertices are indexed cyclically modulo six. The arrows $\arw{a},\ldots,\arw{f}$ go from $i$ to $i+1$ in order of increasing source, and $\arw{g},\ldots,\arw{l}$ go from $i$ to $i+2$ in the same order. In the lettering of Figure~\ref{fig:hex}, the potential of~\cite[\S5.3.1, (5.65)--(5.66)]{BMP} is
\begin{equation}\label{eq:hexW}
 W=\arw{fedcba}+\arw{kig}+\arw{ljh}-\arw{leib}-\arw{fjcg}-\arw{kdha}.
\end{equation}
Figure~\ref{fig:hex} shows the boundary cut used below. The other five boundary cuts are its cyclic translates.

\subsection{Closed paths and the boundary cut}\label{sec:hexcut}
\begin{lemma}\label{lem:hexcycle}
On a stable $J$-module with nonconstant dimension vector, every closed path of positive length acts by zero.
\end{lemma}
\begin{proof}
Give an arrow $\alpha$ the $R$-charge $r(\alpha)=1/3$ for a step of length one and $r(\alpha)=2/3$ for a step of length two. Each face has total charge $2$, and $\sum_{\alpha\text{ incident at }i}(1-r(\alpha))=2$ at each vertex $i$. Thus the torus dimer is algebraically
consistent~\cite[Theorem~10.1]{Bock}. In its toric matrix algebra the center
maps onto each vertex corner~\cite[\S5.2 and Lemma~5.6]{Broom}. Schur's lemma
therefore makes a closed path a scalar on the space at its base vertex.

A simple cycle winds once around the six vertices. Indeed, two turns
would require at least six steps and equality would require six steps of size
two, repeating the starting vertex after three. Up to cyclic word rotation,
there are one hexagon, six pentagons, nine quadrilaterals and two triangles. These are the cyclic decompositions of one turn into steps of one and two.
Six are the faces in $W$, connected by their common arrows. The
derivative at a common arrow equates the two complementary paths. The other
twelve are the six translates of the pair $\vword{123451}$ and $\vword{23462}$. At base $2$ they
are equal because $\partial_{\arw{h}}W$ gives $\vword{4512}=\vword{462}$ in traversal order.
The two cycles in each translated pair meet and together visit all six vertices. The face class also contains the
perimeter cycle. If a simple cycle had nonzero scalar, its nonzero trace would
persist under these substitutions and under rotation. Cutting a cycle at the
two ends of an arrow then gives invertible scalar compositions in both orders,
so the arrow is an isomorphism. Applying this to the perimeter cycle in the face class or to the two cycles in the relevant translated pair forces all six vertex dimensions to agree. A path repeating a vertex contains
a simple cycle, proving the claim.
\end{proof}

Fix a nonconstant $\dvec$ supported on at least two vertices and write
$\theta=B\dvec$, where $\theta_i=d_{i-1}+d_{i-2}-d_{i+1}-d_{i+2}$. The components of this weight satisfy
$\theta_{i+3}=-\theta_i$ and $\theta_i=\theta_{i-1}+\theta_{i+1}$.
The image of the skew matrix $B$ is the two-dimensional plane given by these identities
(two rows of $B$ are independent). After a cyclic rotation a nonzero
$\theta$ belongs to the closure of the sector with positive vertices $1,2,3$
and negative vertices $4,5,6$. Its middle weight $\theta_2=\theta_1+\theta_3$
is strictly positive throughout that closure away from the origin.
If a nonzero $\theta$ vanishes on the support, the support lies in
the opposite pair on a wall. There are no arrows between those vertices.
Genericity then gives a positive-weight summand, ruling out semistability
for $\dvec$ and every nonzero integral dimension vector on the same ray.
In the remaining cases choose $\tau$ with the strict sector signs and
$\tau_1+\tau_2+\tau_4>0$. This last inequality will exclude the three-line submodule supported at $1,2,4$.
In the open sector these inequalities already hold at $\theta$ since
$\theta_4=-\theta_1$. At a nonzero wall, move slightly into the sector and
correct at one vertex in the support with nonzero attractor weight to recover
$\tau(\dvec)=0$. The old strict signs and the strictly positive sum persist.
At $\theta=0$,
$\dvec\in\ker B$ implies $\operatorname{im}B\subset \dvec^\perp$, so an arbitrarily
small interior sector weight is available. In each construction a final generic
perturbation in $\dvec^\perp$ retains the strict inequalities and avoids the finitely
many relevant hyperplanes.

Let $I=\{\arw{f},\arw{k},\arw{l}\}$ as in Figure~\ref{fig:hex}. By Lemma~\ref{lem:hexcycle} and the path extension argument in Section~\ref{sec:bound}, a cut arrow acting nontrivially must lie on a simple path from $\{1,2,3\}$ to $\{4,5,6\}$ with nonzero action. Starting at $1,2,3$ and appending an unused
successor at each step gives exactly six such simple paths meeting $I$.
Five are killed by the following single cyclic-derivative replacements.
\begin{equation*}
\begin{array}{ccl@{\qquad}ccl}
\vword{135624}&=&\vword{1245624}\quad(\partial_{\arw{k}})&
\vword{246135}&=&\vword{2356135}\quad(\partial_{\arw{l}})\\
\vword{35624}&=&\vword{356134}\quad(\partial_{\arw{j}})&
\vword{35124}&=&\vword{346124}\quad(\partial_{\arw{g}})\\
\vword{351246}&=&\vword{3512356}\quad(\partial_{\arw{l}})&&&
\end{array}
\end{equation*}
If the sixth path $\vword{356124}$ were nonzero, choose a vector surviving it. Its
successive images after $\vword{3561}$, $\vword{35612}$ and $\vword{356124}$ span lines at $1,2,4$.
The other exits from these lines, namely $\arw{g},\arw{b},\arw{d},\arw{j}$, all return to vertices already visited. Hence the three lines form a submodule of weight
$\tau_1+\tau_2+\tau_4>0$. This proves that every $\tau$-stable module with this nonconstant dimension vector vanishes on $I$.

\subsection{The six boundary forms}
\begin{proposition}\label{prop:hex}
Let $\dvec$ be a nonconstant dimension vector supported on at least two vertices. There is a generic perturbation $\tau$ of $\theta_{\dvec}$ such that no $\tau$-stable $J$-module has dimension vector $\dvec'\in[0,\dvec]\cap\mathbb Q_{>0}\dvec$.
\end{proposition}
\begin{proof}
For a boundary after vertex $\ell$, let $I_\ell$ contain the arrows passing
that boundary in their forward step of length one or two. It is a cut because
each face winds once. Set $m_\ell=\sum_{\alpha\in I_\ell}d_{s(\alpha)}d_{t(\alpha)}$. Write $q_\ell=q_{I_\ell}$ for the form in Lemma~\ref{lem:bound}. By the preceding cut argument, existence of a stable module of dimension vector $\dvec$ would imply $q_6(\dvec)\le1$ in the chosen labeling.

Moving the boundary past $\ell$ gives $m_\ell-m_{\ell-1}=-d_\ell\theta_\ell$.
Thus the selected $I_6$ maximizes $q_\ell$ throughout the closed sector.
For $\theta=0$ all six values coincide. Averaging gives
\begin{equation*}
 \frac16\sum_\ell q_\ell(\dvec)
 =\frac13\sum_i(d_i-d_{i+1})^2+\frac16\sum_i(d_i-d_{i+2})^2 .
\end{equation*}
For the indicator of a proper nonempty set, this form is at least $1$, with
equality precisely for a singleton or its complement. Indeed, four or more
unit-step edges crossing the set already contribute $4/3$. With two such
crossings the set is a cyclic interval. Exactly two long edges cross an interval
of size $1$ or $5$, and four cross for sizes $2,3,4$. Since $k^2\ge|k|$
for integers $k$, summing the indicator estimates over all nontrivial integer
levels of $\dvec$ bounds the average below by $\max_i d_i-\min_i d_i$.

For a nonconstant $\dvec$, a maximum at most $1$ would imply a single nontrivial
level and $\dvec=n\diagvec\pm \evec_j$. All six forms would equal their average, hence
$d_i\theta_i=0$ for every $i$. If the support contains at least two vertices,
a neighbor of $j$ lies in the support and has weight $1$ or $-1$, since $B\diagvec=0$.
This contradiction excludes every stable module in question.

For $\dvec'=c\dvec\in[0,\dvec]$ with $c\in\mathbb Q_{>0}$, the support is the same and $\theta_{\dvec'}=c\theta_{\dvec}$. The path argument uses the
same strict $\tau$ inequalities, and the dimension estimate applies to $\dvec'$.
This excludes all the stated dimension vectors.
\end{proof}

\section{Semistable rays and the diagonal invariant}\label{sec:bps}
\begin{proof}[Proof of Theorem~\ref{thm:main}]
Let $\dvec$ be nonconstant and supported on at least two vertices. Choose the perturbation constructed for the given surface in Sections~\ref{sec:plane}--\ref{sec:hex}. In a Jordan--Hölder filtration of a semistable module of weight zero, each stable factor $F$ has dimension vector $\dvec'=\dimvec F\in[0,\dvec]$ with $\dvec'\ne0$ and $\tau(\dvec')=0$. Genericity forces $\dvec'=c\dvec$ for some $c\in\mathbb Q_{>0}$. Linearity in~\eqref{eq:self} gives $\theta_{\dvec'}=c\theta_{\dvec}$, and $[0,\dvec']\subseteq[0,\dvec]$, so the same $\tau$ is generic for $\theta_{\dvec'}$. The exclusions in Sections~\ref{sec:plane}--\ref{sec:hex} apply to every such integral $\dvec'$ with the same choice of $\tau$. Thus the semistable stack is empty at our chosen perturbation.

Write $A_*(\dvec;y)$ for the semistable stack coefficient at attractor stability. Mozgovoy and Pioline prove its independence of generic perturbation~\cite[Theorem~3.7]{MP}. To apply that theorem with our finite-box convention, replace the generic perturbation $\tau$ by $\tau_t=(1-t)\theta_{\dvec}+t\tau$ for sufficiently small $t>0$. For every $\uvec\in[0,\dvec]$ the sign of its weight, including zero, stays fixed, so the two choices define the same semistable locus for dimension vector $\dvec$. A further arbitrarily small generic perturbation in $\dvec^\perp$ preserves these finite sign conditions. Thus the perturbation constructed in each degree computes the attractor coefficient. Let $\pvec$ be the primitive generator of the ray, so that $\gcd_i p_i=1$. The stack coefficients and integer invariants on this ray are related by the identity of~\cite[(3.29)]{MP}
\begin{equation}\label{eq:pleth}
 1+\sum_{m\ge1}A_*(m\pvec;y)T^m
    =\Exp\!\left(\frac{\sum_{m\ge1}\Omega_*(m\pvec;y)T^m}{y^{-1}-y}\right),
\end{equation}
where $\Exp$ is the plethystic exponential. On the nonconstant rays just considered, the left side is $1$ in all degrees. Taking the plethystic logarithm gives vanishing at every multiple. On a vertex ray the only arrow tuple is zero and the degree-$m$ stack is the classifying stack of $\mathrm{GL}_m$. Its normalized series is $\Exp(T/(y^{-1}-y))$~\cite[Example~2.7]{MP}. This gives $1$ at $\evec_i$ and zero at $m\evec_i$ for $m>1$.

Finally the toric degree-zero formula gives, for every $n\ge1$,
\begin{equation*}
          \Omega_*(n\diagvec;y)=(-y)^{-3}P_c(X;y).
\end{equation*}
Here $P_c$ denotes the compactly supported virtual Poincar\'e polynomial. This is Descombes's toric diagonal calculation~\cite[Proposition~3.5(i), (3.11), (3.16)]{Des}, with the realization and sign of~\cite[Remark~5.2, (5.5)]{MP}. Put $q=y^2$. Since $X$ is a line bundle over $S$, $P_c(X;y)=qP_c(S;y)$. For the plane, $P_c(\PP^2;y)=1+q+q^2$, giving $\Omega_*(n\diagvec;y)=-y^3-y-y^{-1}$ for local $\PP^2$ and every $n\ge1$. The two projective-line bundles $\F_0,\F_1$ have polynomial $(1+q)^2$. Blowing up $k$ points of $\PP^2$ adds $kq$ to $1+q+q^2$, giving $1+(k+1)q+q^2$ for $\dP_k$, $k=2,3$. Thus $(-y)^{-3}qP_c(S;y)=-y^3-b_2(S)y-y^{-1}$ in each case.
\end{proof}

\section{Local \texorpdfstring{$\PdP_2$}{PdP2} and the deformation to \texorpdfstring{$\dP_2$}{dP2}}\label{sec:pseudo}
\begin{figure}[htbp]
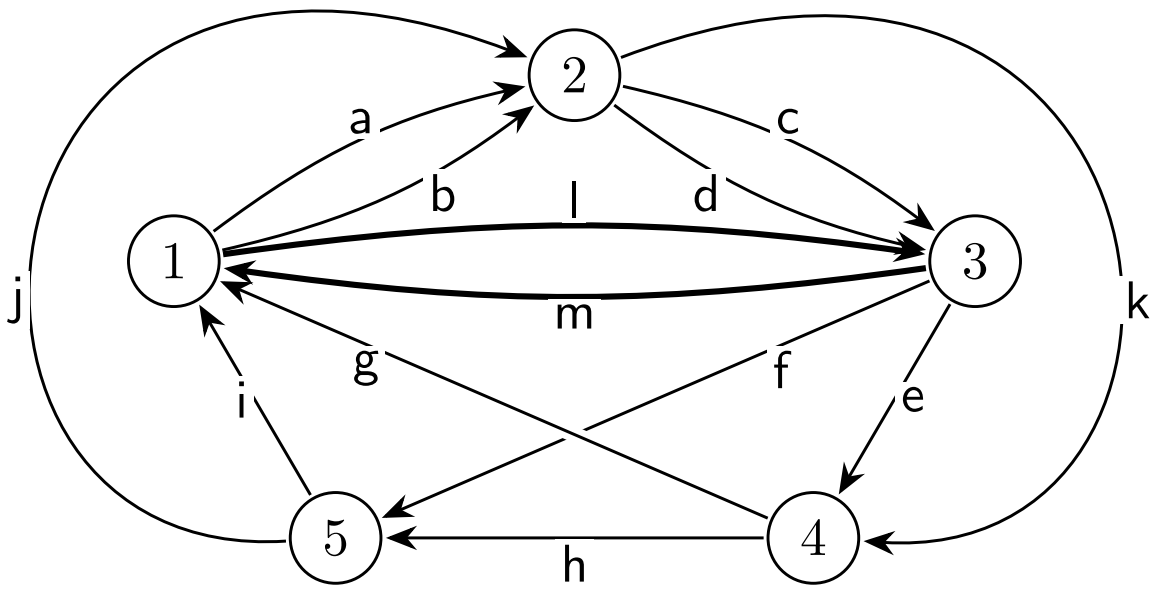

\centering
\FiveVertexQuiver{1}
\caption{Local $\PdP_2$. The two heavy solid arrows $\arw{l}$ and $\arw{m}$ form an oriented two-cycle on vertices $1$ and $3$. Deleting them recovers the quiver in Figure~\ref{fig:dp}.}
\label{fig:pseudo}
\end{figure}

Figure~\ref{fig:pseudo} retains the arrow names $\arw{a},\ldots,\arw{k}$ of Figure~\ref{fig:dp} and adds $\arw{l}:1\to3$ and $\arw{m}:3\to1$. The five-vertex potential of~\cite[(6.53)]{MP} is
\begin{equation}\label{eq:pseudoW}
 W_0=\arw{gkb}+\arw{ifl}+\arw{mda}+\arw{jhec}-\arw{gel}-\arw{mcb}-\arw{jfd}-\arw{ihka}.
\end{equation}

The added arrows are opposite, so the two quivers have the same skew Euler form and the same attractor weights. To find the effect of changing the potential, we first compare their total stack series at trivial stability. After identifying vertex spaces on the invertible part of a central endomorphism, the remaining arrows $\arw{b},\arw{d}$ define an oriented two-cycle. The comparison reduces to a difference of traces at its vertices. The odd-length nilpotent chains of this two-cycle account for the two extra families in Theorem~\ref{thm:pseudo}.

Write $x^{\dvec}$ for the monomial of dimension vector $\dvec$ in the completed quantum torus of~\cite[\S3.1]{MP}. Its multiplication is twisted by the skew Euler form. Denote the total unframed stack series at trivial stability by $\mathcal A_P$ for~\eqref{eq:pseudoW} and by $\mathcal A_D$ for~\eqref{eq:dpW}. Recall that $\hvec=\evec_1+\evec_3$, $\kvec=\evec_2+\evec_4+\evec_5$ and $\diagvec=\hvec+\kvec$. Both $\hvec$ and $\kvec$ lie in the radical of the skew Euler form, as is seen by substituting them in~\eqref{eq:dpplane}.

\begin{proposition}\label{prop:ratio}
In the common quantum torus, with $q=y^2$, one has
\begin{equation}\label{eq:ratio}
 \mathcal A_P=\mathcal A_D\,
 \Exp\!\left(\frac{1}{1-q^{-1}}
   \sum_{n\ge0}\bigl(x^{n\diagvec+\hvec}+x^{n\diagvec+\kvec}\bigr)\right).
\end{equation}
The displayed plethystic exponential is a central series.
\end{proposition}

\subsection{Comparing the total stack series}\label{sec:deform}
For a function $f:Y\to\mathbb A^1$ write
\begin{equation*}
 D(Y,f)=[f^{-1}(0)]-[f^{-1}(1)] .
\end{equation*}
Brackets denote compactly supported virtual Poincar\'e classes, also used for quotient stacks of linear algebraic groups by the usual localized realization. Thus $[\mathbb A^1]=q$. We first take this difference on the entire affine space of arrow maps. Suppose $Y=X_0\times E$, where $E$ is a vector space of dimension $b$, and let $R:X_0\to E^*$ and $g:X_0\to\mathbb A^1$ be regular maps. For $f(x,B)=\langle B,R(x)\rangle+g(x)$ one has
\begin{equation}\label{eq:fiberdiff}
        D(Y,f)=q^b D\bigl(R^{-1}(0),g|_{R^{-1}(0)}\bigr).
\end{equation}
Indeed, away from $R(x)=0$ the two fibers are affine hyperplane bundles of the same rank, Zariski locally on the base. At $R(x)=0$ the full $B$-space occurs over the corresponding fiber of $g$. For a quiver $Q$ with a cut, taking $g=0$ gives exactly the total stack coefficient of~\cite[(2.41)]{MP} after multiplying $D$ by $(-y)^{\chi_Q(\dvec,\dvec)}/[G_{\dvec}]$. Here $\chi_Q(\dvec,\dvec)=\sum_i d_i^2-\sum_{\alpha\in Q_1}d_{s(\alpha)}d_{t(\alpha)}$ and $G_{\dvec}=\prod_i\mathrm{GL}_{d_i}$.

Use the Cremonesi--S\'a deformation~\cite[(A.3)--(A.4)]{CS} at parameter one,
\begin{equation*}
                 W_1=W_0+\arw{ml}-\arw{jhk}.
\end{equation*}
The correspondence from their vertex labels to ours is $(1,2,3,4,5)\mapsto(3,1,4,5,2)$. In our right-to-left convention the change of variables is
\begin{equation*}
 \begin{aligned}
 \widehat{\arw{l}}&=\arw{l}+\arw{da}-\arw{cb},&
 \widehat{\arw{m}}&=\arw{m}+\arw{if}-\arw{ge},\\
 \widehat{\arw{k}}&=\arw{ec}-\arw{k},&
 \widehat{\arw{j}}&=\arw{j}+\arw{ai}.
 \end{aligned}
\end{equation*}
These are invertible polynomial substitutions between maps with the same endpoints, equivariant under $G_{\dvec}$. Completing the product $\widehat{\arw{m}}\widehat{\arw{l}}$ and gathering the other terms gives, up to cyclic rotation,
\begin{equation}\label{eq:splitW}
 W_1=\widehat{\arw{m}}\widehat{\arw{l}}+\arw{ifcb}+\arw{geda}
       +\widehat{\arw{j}}\arw{h}\widehat{\arw{k}}
       -\arw{g}\widehat{\arw{k}}\arw{b}-\widehat{\arw{j}}\arw{fd}-\arw{iheca}.
\end{equation}
The last six terms give the potential in~\eqref{eq:dpW}. Integrating over $\widehat{\arw{m}}$ in~\eqref{eq:fiberdiff} sets $\widehat{\arw{l}}=0$ and contributes $q^{d_1d_3}$. The two extra arrows lower $\chi_Q(\dvec,\dvec)$ by $2d_1d_3$. Hence the normalized total fiber differences for $W_0$ and $W_1$ are precisely $\mathcal A_P$ and $\mathcal A_D$, respectively.

We next integrate both potentials in their original coordinates along $C=\{\arw{a},\arw{c},\arw{f},\arw{g}\}$, the cut $I'$ of $W_0$ in~\cite[(6.54)]{MP}. The complement $Q\setminus C$ retains the oriented two-cycle on $\arw{l},\arw{m}$, so $C$ is not an internal perfect matching. Here the cut serves to compare the two stack series. Let $Z_{\dvec}$ be the variety of the nine remaining arrow maps satisfying
\begin{equation}\label{eq:resid}
        \arw{md}=\arw{ihk},\qquad \arw{jhe}=\arw{bm},\qquad \arw{li}=\arw{dj},\qquad \arw{kb}=\arw{el}.
\end{equation}
These are the four cut relations $\partial_\alpha W_0=0$ for $\alpha\in C$. Since $W_1-W_0$ uses no arrow of $C$,~\eqref{eq:fiberdiff} gives the coefficients of $x^{\dvec}$ in $\mathcal A_P$ and $\mathcal A_D$, respectively, as
\begin{equation}\label{eq:cutpair}
 \frac{(-y)^{q_C(\dvec)}}{[G_{\dvec}]}\,[Z_{\dvec}],
 \qquad
 \frac{(-y)^{q_C(\dvec)}}{[G_{\dvec}]}\,
        D\bigl(Z_{\dvec},\tr(\arw{ml})-\tr(\arw{jhk})\bigr).
\end{equation}
Here $q_C(\dvec)=\chi_Q(\dvec,\dvec)+2\sum_{\alpha\in C}d_{s(\alpha)}d_{t(\alpha)}$ is the cut form of~\eqref{eq:bound} for the quiver including $\arw{l},\arw{m}$. Both coefficients are now expressed on the same representation variety $Z_{\dvec}$. We may stratify it and take the ordinary fiber difference on each stratum.

\subsection{The central endomorphism on the cut algebra}\label{sec:central}
On a representation of~\eqref{eq:resid} define an endomorphism $z$ by its five components
\begin{equation}\label{eq:central}
         (z_1,z_2,z_3,z_4,z_5)=(\arw{ml},\arw{jhk},\arw{lm},\arw{kjh},\arw{hkj}).
\end{equation}
The maps $\arw{l},\arw{m},\arw{j},\arw{h},\arw{k}$ intertwine these components by cyclic rotation. The four identities~\eqref{eq:resid} give the same property for the remaining maps. Indeed $\arw{bml}=\arw{jhel}=\arw{jhkb}$, $\arw{lmd}=\arw{lihk}=\arw{djhk}$, $\arw{elm}=\arw{kbm}=\arw{kjhe}$ and $\arw{mli}=\arw{mdj}=\arw{ihkj}$. Thus $z$ is functorial and commutes with every arrow.

The Fitting decomposition for $z$ splits every such representation into its nilpotent and invertible parts. On strata of fixed ranks $\operatorname{rank}(z_i^N)$ at every vertex, with $N\ge\max(1,|\dvec|)$, its kernels and images at the vertices vary algebraically. After passage to the base-change quotient the stratum is the product of the two corresponding stacks. On the nilpotent part $\tr(z_1)-\tr(z_2)=0$. On the invertible part the arrows $\arw{l},\arw{m}$ and $\arw{j},\arw{h},\arw{k}$ are isomorphisms, since all cyclic products in~\eqref{eq:central} are invertible. If the common dimensions at vertices $1,3$ and at vertices $2,4,5$ are $r$ and $s$, respectively, its dimension vector is $\iota(r,s)=r\hvec+s\kvec=(r,s,r,s,s)$.

The normalization in~\eqref{eq:cutpair} respects this splitting. Indeed,
\begin{align*}
 q_C(\dvec)
 &= (d_1-d_3)^2+(d_1-d_3)(d_4-d_5)\\
 &\quad+\tfrac12\big[(d_2-d_4)^2+(d_4-d_5)^2+(d_5-d_2)^2\big].
\end{align*}
The cut form is invariant under translation by $\iota(r,s)$ for $r,s\in\Z$ and vanishes on $\iota(\Z^2)$. The same sublattice is in the radical of the skew Euler form, so there is no quantum-torus factor in multiplying the two series. Consequently, $\mathcal A_P=\mathcal N\mathcal I_0$ and $\mathcal A_D=\mathcal N\mathcal I_1$, where $\mathcal N$ is their common nilpotent factor and the $\mathcal I_\epsilon$ are central with constant term $1$. It suffices to compute $\mathcal I_0/\mathcal I_1$.

On the invertible part, identify the spaces at $1,3$ with $U$ by $\arw{l}$ and those at $2,4,5$ with $V$ by $\arw{k},\arw{h}$. In these frames $\arw{l}=\mathrm{id}_U$, $\arw{k}=\arw{h}=\mathrm{id}_V$, $\arw{m}=z_U$ and $\arw{j}=z_V$. The relations~\eqref{eq:resid} give $\arw{e}=\arw{b}$ and $\arw{i}=z_U\arw{d}=\arw{d}z_V$, with $z_V\arw{b}=\arw{b}z_U$. This identifies the quotient stack with the stack of pairs $(B,z)$ consisting of a representation
\begin{equation*}
                  B=(U\mathrel{\substack{\xrightarrow{\ \arw{b}\ }\\[-.6ex]\xleftarrow[\ \arw{d}\ ]{}}}V)
\end{equation*}
of the oriented two-cycle and an automorphism $z$ of $B$. The functions defining $\mathcal I_0$ and $\mathcal I_1$ are zero and $\tr(z_U)-\tr(z_V)$.

\subsection{Odd strings and the integer invariants}\label{sec:strings}
We use one multiplicative property of $D$. If $f_i:Y_i\to\mathbb A^1$ admit algebraic $\C^*$-actions scaling the functions with weight one, then
\begin{equation}\label{eq:productD}
     D(Y_1\times Y_2,f_1+f_2)=D(Y_1,f_1)\,D(Y_2,f_2).
\end{equation}
Each function is a product fibration over $\C^*$. Partitioning the base of the sum according to whether a summand is zero gives~\eqref{eq:productD}, using $[\mathbb A^1\setminus\{0,1\}]-[\C^*]=-1$. This applies below by scalar multiplication of the automorphisms.

The automorphism $z$ is invertible throughout the remaining calculation. To find the part on which its two vertex traces differ, we split the underlying two-cycle representation $B$ by a second operator. On $U\oplus V$ let $\sigma$ act by $\arw{b}$ on $U$ and by $\arw{d}$ on $V$. The Fitting decomposition of the degree-preserving map $\sigma^2$ splits $B$ into two representations, and every automorphism preserves the splitting. On the part where $\sigma^2$ is invertible, $\arw{b}$ is an isomorphism intertwining $z_U$ with $z_V$, so their trace difference is zero. This whole factor is common to $\mathcal I_0$ and $\mathcal I_1$.

For nilpotent $\sigma$ the indecomposables are Jordan chains alternating between $U$ and $V$, specified by their length and starting vertex. Indeed the usual construction of a Jordan basis can be made homogeneous for the $\Z/2$-grading. The kernels, images and their intersections are graded, so homogeneous basis elements in the successive quotients admit homogeneous lifts. For a fixed dimension vector there are finitely many direct-sum types. For one such representation $B=\bigoplus_R R^{m_R}$, let $\epsilon_R=\dim_{\C}R_U-\dim_{\C}R_V$. The semisimple quotient of $\operatorname{End}(B)$ is $\prod_R\operatorname{Mat}_{m_R}(\C)$, with a section acting on multiplicity spaces. Its radical is nilpotent and its elements have zero trace at each vertex. Thus on $\operatorname{Aut}(B)$ the trace difference is $\sum_R\epsilon_R\tr(T_R)$ for $T_R\in\mathrm{GL}_{m_R}$. The projection to $\prod_R\mathrm{GL}_{m_R}$ has affine-space fibers given by the radical. Their class cancels against the identical factor in $[\operatorname{Aut}(B)]$, the denominator of the orbit contribution in~\eqref{eq:cutpair}. Explicitly $\operatorname{Aut}(B)$ is an extension of the product of general linear groups by a split unipotent group, so its torsors are Zariski locally trivial. Formula~\eqref{eq:productD} now separates the contributions of the different $R$.

Even-length chains have $\epsilon_R=0$ and cancel from the ratio. For a fixed odd chain $\epsilon_R=\pm1$, changing the sign of the trace preserves its fiber difference by $T\mapsto-T$. For multiplicity $m$, the zero function gives coefficient $1$. The function $\tr$ gives $D_m/[\mathrm{GL}_m]$ with
\begin{equation}\label{eq:trace}
       D_m=D(\mathrm{GL}_m,\tr)=(-1)^m q^{m(m-1)/2}.
\end{equation}
To check this, fix the first $m-1$ linearly independent rows and denote their span by $E$. The last row ranges over $\mathbb A^m\setminus E$. On $\mathbb A^m$ its last coordinate makes the two trace fibers translates, and the same holds on $E$ unless $E$ is the hyperplane of last coordinate zero. In that case the fixed rows are $(B',0)$ with $B'\in\mathrm{GL}_{m-1}$, and the trace is $\tr B'$ on the excluded $E$. The cancellations hold in families by local triviality of the affine hyperplanes. Hence $D_m=-q^{m-1}D_{m-1}$ with $D_0=1$.

Let $(r,s)=\dimvec R=(\dim_{\C}R_U,\dim_{\C}R_V)$ for the two-vertex chain $R$ and put $T=x^{\iota(r,s)}$. The coefficient in~\eqref{eq:trace} divided by $[\mathrm{GL}_m]$ is $\prod_{j=1}^{m}(1-q^j)^{-1}$. Apply the $q$-binomial identity coefficientwise in $\mathbb Q(q)[[T]]$, with Adams operations $\psi_k(q)=q^k$ and $\psi_k(T)=T^k$. For this chain the ratio is
\begin{equation*}
 \frac{\sum_{m\ge0}T^m}
      {\sum_{m\ge0}T^m/\prod_{j=1}^m(1-q^j)}
   =\frac{\Exp(T)}{\Exp(T/(1-q))}
   =\Exp\!\left(\frac{T}{1-q^{-1}}\right).
\end{equation*}
A chain of length $2n+1$ has two-vertex dimension vector $(n+1,n)$ or $(n,n+1)$, precisely one for each starting vertex. These give $n\diagvec+\hvec$ and $n\diagvec+\kvec$. Multiplication over the odd chains proves Proposition~\ref{prop:ratio}.

\begin{corollary}\label{cor:dt-difference}
Fix a nonzero dimension vector $\dvec$. Let $\tau\in\dvec^\perp$ be generic for $\dvec$ in the sense that $\tau(\uvec)\ne0$ for every integral $\uvec\in[0,\dvec]$ outside $\mathbb Q\dvec$. Write $\Omega^P_\tau$ and $\Omega^D_\tau$ for the unframed integer refined DT invariants of the $\PdP_2$ and $\dP_2$ models, respectively, at this same weight. Then
\[
 \Omega^P_\tau(\dvec;y)-\Omega^D_\tau(\dvec;y)=
 \begin{cases}
 -y & \dvec=n\diagvec+\hvec\ \text{or}\ \dvec=n\diagvec+\kvec,\quad n\ge0,\\
 0 & \text{otherwise}.
 \end{cases}
\]
\end{corollary}
\begin{proof}
Use the slope $\mu_\tau(\uvec)=\tau(\uvec)/|\uvec|$. The normalization $\tau(\dvec)=0$ entails no loss for slope stability, since replacing any weight $\lambda$ by $\lambda-\mu_\lambda(\dvec)|\cdot|$ shifts all slopes by the same constant. For either model, the Harder--Narasimhan identity expresses the total stack series uniquely as a product of slope series in decreasing order~\cite[Theorem~3.1, (3.9)]{MP}. Group the monomials in the exponent in~\eqref{eq:ratio} by slope. The plethystic exponential of each group is central, and all its nonconstant terms have the same slope. Moving these factors to their respective slopes and using uniqueness gives
\[
 \mathcal A^\tau_{P,0}=\mathcal A^\tau_{D,0}\,
 \Exp\!\left(\frac{1}{1-q^{-1}}
 \sum_{\substack{n\ge0,\ \uvec\in\{\hvec,\kvec\}\\
                  \tau(n\diagvec+\uvec)=0}}x^{n\diagvec+\uvec}\right),
\]
where $\mathcal A^\tau_{P,0}$ and $\mathcal A^\tau_{D,0}$ are the slope-zero stack series. Only finitely many factors contribute in bounded total dimension.

To extract degree $\dvec$, discard degrees outside $[0,\dvec]$. They cannot contribute under multiplication or the Adams operations. The remaining nonzero degrees of slope zero are proportional to $\dvec$, so their quantum-torus product is untwisted. We may thus take the plethystic logarithm and multiply its degree-$\dvec$ coefficient by $y^{-1}-y$ to obtain the integer invariant~\cite[(3.12)]{MP}. Equivalently, one may perturb $\tau$ within $\dvec^\perp$ to a weight with integral kernel of rank one while preserving all signs in $[0,\dvec]$, so that all semistable loci entering this coefficient stay the same. Since $\tau(\dvec)=0$, the correction at a listed degree is $(y^{-1}-y)/(1-q^{-1})=-y$. Every other coefficient of the logarithmic correction is zero.
\end{proof}

\begin{proof}[Proof of Theorem~\ref{thm:pseudo}]
The two quivers have the same skew Euler form, so they admit the same generic perturbation of the attractor weight at $\dvec$. Apply Corollary~\ref{cor:dt-difference} at that perturbation and substitute the $\dP_2$ invariants from Theorem~\ref{thm:main}.
\end{proof}

\paragraph{Use of AI.}
The author used OpenAI Codex to explore proof strategies, check calculations and references, draft and revise the manuscript, and prepare the quiver diagrams. The author takes responsibility for the contents of this paper.

\medskip
\noindent\begin{minipage}{\linewidth}
\small\raggedright
Fudan University, Shanghai, China\\
Shanghai Institute for Mathematics and Interdisciplinary Sciences (SIMIS), Shanghai, China\\[2pt]
\href{mailto:25114020022@m.fudan.edu.cn}{\nolinkurl{25114020022@m.fudan.edu.cn}}
\end{minipage}

\begin{thebibliography}{99}
\bibitem{BMP} G. Beaujard, J. Manschot and B. Pioline, Vafa--Witten invariants from exceptional collections, \emph{Comm. Math. Phys.} \textbf{385} (2021), 101--226. \href{https://arxiv.org/abs/2004.14466v5}{arXiv:2004.14466v5}.
\bibitem{Bock} R. Bocklandt, Consistency conditions for dimer models, \emph{Glasg. Math. J.} \textbf{54} (2012), 429--447. \href{https://doi.org/10.1017/S0017089512000080}{doi:10.1017/S0017089512000080}.
\bibitem{BDLP} P. Bousseau, P. Descombes, B. Le Floch and B. Pioline, BPS dendroscopy on local $\PP^2$, \emph{Comm. Math. Phys.} \textbf{405} (2024), article 108. \href{https://doi.org/10.1007/s00220-024-04938-3}{doi:10.1007/s00220-024-04938-3}.
\bibitem{Broom} N. Broomhead, Dimer models and Calabi--Yau algebras, \emph{Mem. Amer. Math. Soc.} \textbf{215} (2012), no.~1011. \href{https://arxiv.org/abs/0901.4662}{arXiv:0901.4662}.
\bibitem{CS} S. Cremonesi and J. S\'a, Zig-zag deformations of toric quiver gauge theories. Part I. Reflexive polytopes, \emph{J. High Energy Phys.} \textbf{05} (2024), article 114. \href{https://doi.org/10.1007/JHEP05(2024)114}{doi:10.1007/JHEP05(2024)114}.
\bibitem{Des} P. Descombes, Cohomological DT invariants from localization, \emph{J. Lond. Math. Soc.} \textbf{106} (2022), 2959--3007. \href{https://doi.org/10.1112/jlms.12653}{doi:10.1112/jlms.12653}.
\bibitem{KNP} A. Kasprzyk, B. Nill and T. Prince, Minimality and mutation-equivalence of polygons, \emph{Forum Math. Sigma} \textbf{5} (2017), e18. \href{https://arxiv.org/abs/1501.05335}{arXiv:1501.05335}.
\bibitem{Keller} B. Keller, Deformed Calabi--Yau completions, with an appendix by M. Van den Bergh, \emph{J. Reine Angew. Math.} \textbf{654} (2011), 125--180. \href{https://arxiv.org/abs/0908.3499}{arXiv:0908.3499}. See also the author's \href{https://webusers.imj-prg.fr/~bernhard.keller/publ/KellerCorrCYCompletion.pdf}{correction to Theorem~6.10}.
\bibitem{LPR} B. Le Floch, B. Pioline and R. Raj, BPS dendroscopy on local $\PP^1\times\PP^1$, \emph{Ann. Henri Poincar\'e} (2026). \href{https://doi.org/10.1007/s00023-026-01666-3}{doi:10.1007/s00023-026-01666-3}.
\bibitem{MP} S. Mozgovoy and B. Pioline, Attractor invariants, brane tilings and crystals, \emph{Ann. Inst. Fourier} \textbf{75} (2025), 1331--1414. \href{https://doi.org/10.5802/aif.3682}{doi:10.5802/aif.3682}.
\bibitem{Nak} Y. Nakajima, On $2$-representation infinite algebras arising from dimer models, \emph{Q. J. Math.} \textbf{73} (2022), 1517--1553. \href{https://arxiv.org/abs/1806.05331}{arXiv:1806.05331}.
\end{thebibliography}
\end{document}